\documentclass[a4paper,11pt,twoside,notitlepage,reqno]{amsart}
\usepackage[T1]{fontenc}
\usepackage[utf8]{inputenc}
\usepackage{lmodern,microtype}
\usepackage{mathrsfs}
\usepackage[a4paper,margin=30mm]{geometry}
\usepackage{amsmath,amssymb,amsthm,mathtools,bm,mathrsfs}
\usepackage{enumitem,booktabs,array,tabularx,needspace,xcolor}
\usepackage[colorlinks=true,linkcolor=blue!40!black,citecolor=blue!40!black,urlcolor=blue!45!black]{hyperref}
\hypersetup{pdftitle={Inverse problems for fractional elasticity with variable elastic coefficients},pdfauthor={Song-Ren Fu}}
\newtheorem{theorem}{Theorem}[section]
\newtheorem{proposition}[theorem]{Proposition}
\newtheorem{lemma}[theorem]{Lemma}
\newtheorem{corollary}[theorem]{Corollary}
\theoremstyle{definition}
\newtheorem{remark}[theorem]{Remark}

\numberwithin{equation}{section}
\newcommand{\R}{\mathbb R}
\newcommand{\tempered}{\mathscr{S}^{\prime}}
\newcommand{\Om}{\Omega}
\newcommand{\Oe}{\Omega_e}
\newcommand{\dd}{\,\mathrm d}
\newcommand{\A}{\mathsf A}
\newcommand{\K}{\mathsf K}
\newcommand{\Ci}{\mathbb C}
\newcommand{\Div}{\operatorname{div}}
\newcommand{\tr}{\operatorname{tr}}
\newcommand{\supp}{\operatorname{supp}}
\newcommand{\ee}{\mathbf e}
\newcommand{\norm}[1]{\left\lVert#1\right\rVert}
\newcommand{\ip}[2]{\left\langle#1,#2\right\rangle}
\newcommand{\cN}{\mathcal N}

\setlist{itemsep=3pt,topsep=5pt,leftmargin=20pt}
\allowdisplaybreaks[2]
\title[Inverse problems for fractional elasticity]{Inverse problems for fractional elasticity with variable elastic coefficients}
\author[S. Fu]{Song-Ren Fu}
\address{School of Mathematics and Statistics, Northwestern Polytechnical University, Xi'an 710129, Shaanxi, PR China.}
\email{songrenfu@nwpu.edu.cn}
\author[L. Li]{Li Li}
\address{Yau Mathematical Sciences Center, Tsinghua University, Beijing, PR China.}
\email{lili19940301@mail.tsinghua.edu.cn}
\date{}
\begin{document}
	\begin{abstract}
		In this paper, we study inverse problems arising in a symmetric model of fractional elasticity with variable coefficients. The same unknown elasticity tensor appears in the local and fractional parts, and the Euclidean fractional Laplacian and the exterior coefficients are fixed. We prove that the partial exterior Dirichlet-to-Neumann map uniquely determines a bounded measurable reciprocal elasticity tensor. In particular, both variable Lam\'e coefficients are determined in the isotropic case. The proof relies on an entanglement principle, Runge approximation, and localization at Lebesgue points. For isotropic coefficients with ordered continuous contrasts in the bulk and shear moduli, we also prove uniqueness from one compressional exterior input, and from one scalar observation at a single exterior point with varying inputs. Finally, we determine all three bounded measurable coefficients in a quadratic local elastic nonlinearity by higher-order linearization and Runge approximation of suitable polynomial fields.
		
	\end{abstract}
	\maketitle
	
	\section{Introduction}
	\label{sec:introduction}
	
	The inverse problem of elasticity concerns the determination of the mechanical properties of an elastic medium from suitable measurements of its response to applied forces or boundary excitations. Such problems arise in a variety of applications, including nondestructive evaluation, material characterization, structural health monitoring, and medical imaging (e.g., see \cite{BonnetConstantinescu}). In the classical theory of linear elasticity, the mechanical behavior of a material is described by the constitutive relation between stress and strain. For isotropic materials, this relation is characterized by two Lamé parameters, whereas anisotropic materials require a more general fourth-order elasticity tensor. Recovering these coefficients from boundary measurements is a fundamental problem in inverse elasticity and has received considerable attention in the mathematical literature, see for example \cite{ER} and the references therein. The problem is particularly challenging because the coefficients enter a coupled system of partial differential equations, and their determination from incomplete boundary information requires a careful analysis of the underlying elliptic system.
	
	Classical elasticity models are based on a local constitutive law, in which the stress at a given point depends only on the strain at that point. However, for heterogeneous materials and media with significant microstructural effects, such as composites and porous materials, nonlocal interactions also play an important role in describing their mechanical behavior. Nonlocal elasticity models account for interactions over a spatial length scale and provide a framework for incorporating such effects into continuum mechanics. Among these models, fractional-order operators offer a useful mathematical description of spatially nonlocal behavior. Their introduction leads to new analytical structures and, consequently, to inverse problems that differ substantially from their classical local counterparts. In particular, the nonlocal character of fractional operators gives rise to strong unique continuation properties and associated Runge approximation results, which provide powerful tools for recovering unknown material parameters from exterior measurements.
	
	In this paper the nonlocal correction is defined by applying the fractional Laplacian to the classical strain. This differs from the two-point fractional gradient used, for instance, in the fractional elasticity model of Covi, de Hoop, and Salo~\cite{CDHS}. Let $\Om\subset\R^3$ be a bounded domain with smooth boundary, and let $\Oe=\R^3\setminus\overline\Om$. For a displacement $u:\R^3\to\R^3$, set
	\begin{equation}\label{eq:strain}
		G=\nabla u=(\partial_j u_i)_{i,j=1}^3,\quad e(u)=\tfrac12(\nabla u+\nabla u^T).
	\end{equation}
	where $\partial_j=\frac{\partial}{\partial x_j}$ for $j=1,2,3$. 
	We write $I$ for the $3\times3$ identity matrix, $\ee_1,\ee_2,\ee_3$ for the standard basis of $\R^3$, and 
	$$\operatorname{Sym}(3):=\{E\in\R^{3\times3}:E^T=E\}$$. 
	For real matrices, $F:H=\tr(F^TH)$ denotes the Frobenius product and $|F|^2=F:F$, where $\tr$ denotes the trace. All material coefficients and physical fields are real-valued. 
	The constitutive tensor $\Ci=(C_{ijkl})$ acts on symmetric matrices by 
	$$(\Ci E)_{ij}=\sum_{k,l}C_{ijkl}E_{kl}.$$
	Given a constant positive tensor $\Ci_\infty$, we use $\mathfrak E$ to denote the collection of real bounded measurable tensors satisfying
	\begin{equation}\label{eq:generaladmissible}
		\begin{gathered}
			C_{ijkl}=C_{jikl}=C_{ijlk}=C_{klij},\quad
			\Ci E:E\geq c_0|E|^2\quad(E=E^T),\\
			\Ci=\Ci_\infty\quad\text{a.e. on }\Oe,
		\end{gathered}
	\end{equation}
	for some constant $c_0> 0$. The minor symmetries express the symmetric stress--strain structure while the major symmetry expresses reciprocity. In three dimensions there are 21 independent coefficients.
	
	We define the positive local elasticity operator by
	\begin{equation}\label{eq:localA}
		\A_{\Ci}u=-\Div(\Ci e(u)).
	\end{equation}
	Here the divergence of a matrix is taken rowwise. Throughout the paper, we assume that $0<s<1$, and the fractional Laplacian acts componentwise on the whole space $\R^3$. We consider the symmetric fractional elasticity operator
	\begin{equation}\label{eq:mainoperator}
		P_{\Ci}=\A_{\Ci}+\kappa (-\Delta)^{s/2}\A_{\Ci}(-\Delta)^{s/2},\quad \kappa>0.
	\end{equation}
	Its order is $2+2s$. The fractional power $s$ and the scale coefficient $\kappa$ are fixed.
	
	The isotropic specialization is
	\begin{equation}\label{eq:tensor}
		\Ci_{\lambda,\mu}E=\lambda(\tr E)I+2\mu E.
	\end{equation}
	Then $\A_{\lambda,\mu}$ coincides with the convention $-L_{\lambda,\mu}$ in~\cite{Li}.For isotropic statements, we assume that the known constant exterior tensor $\mathbb C_\infty$ is isotropic and write $\mathbb C_\infty=\mathbb C_{\lambda_\infty,\mu_\infty},$ where $\lambda_\infty,\mu_\infty$ are fixed known constants
	satisfying $\mu_\infty>0$ and $3\lambda_\infty+2\mu_\infty>0.$
	We use $\mathfrak A$ to denote the collection of real
	$\lambda,\mu\in L^\infty(\mathbb R^3)$ satisfying
	\begin{equation}\label{eq:admissible}
		\mu\geq c_0,\quad 3\lambda+2\mu\geq c_0,\quad
		(\lambda,\mu)=(\lambda_\infty,\mu_\infty)\text{ on }\Oe.
	\end{equation}
	
	\subsection{Physical motivation for the variable model}
	Tarasov and Aifantis~\cite{TA} obtain constitutive relations with fractional spatial corrections from a convolutional stress law and a power-law expansion of spatial dispersion. For a constant elasticity tensor, a typical positive correction has the form
	\begin{equation}\label{eq:constantstress}
		\sigma=\Ci_\infty\big(I+\ell^{2s}(-\Delta)^s\big)e(u).
	\end{equation}
	Here $\ell>0$ is a known internal length of the material. 
	
	A variable tensor is motivated by a material whose local stiffness changes with composition, porosity, or damage. Allowing bounded measurable coefficients also describes idealized interfaces between phases. A reciprocal anisotropic elasticity tensor provides a natural framework for describing materials with direction-dependent mechanical properties, such as fiber-reinforced composites. In the present model, the same elasticity tensor governs both the local and nonlocal fractional contributions, providing a unified description of the material's elastic behavior while accounting for its directional dependence. These considerations motivate the modeling framework adopted in this paper.
	
	For constant coefficients, \eqref{eq:mainoperator} coincides with $(I+\kappa (-\Delta)^s)\A_{\Ci}$.
	In the general variable case, the ordering of the fractional and multiplication operators matters. Here we choose the positive stored energy
	\begin{equation}\label{eq:energyintro}
		\mathcal E_{\Ci}(u)=\frac12\int_{\R^3}e(u):\Ci e(u)\dd x
		+\frac\kappa2\int_{\R^3}(-\Delta)^{s/2}e(u):\Ci (-\Delta)^{s/2}e(u)\dd x.
	\end{equation}
	Let $\Ci^{1/2}$ denote the positive square root of $\Ci$ acting on $\operatorname{Sym}(3)$. Thus, the two energy terms are one half of the squared $L^2$ norms of $\Ci^{1/2}e(u)$ and $\sqrt\kappa\,\Ci^{1/2}(-\Delta)^{s/2}e(u)$. Positivity of $\Ci$ gives a positive quadratic energy, and its major symmetry gives reciprocity. For $u,v\in H^{1+s}(\R^3;\R^3)$, self-adjointness of the fractional Laplacian gives
	\[
	\frac{\dd}{\dd\varepsilon}\mathcal E_{\Ci}(u+\varepsilon v)\Big|_{\varepsilon=0}
	=\mathcal B_{\Ci}(u,v)=\ip{P_{\Ci}u}{v}.
	\]
	The bilinear form $\mathcal B_{\Ci}$ is defined in~\eqref{eq:bilinearintro}, and the last expression is the $H^{-1-s}$--$H^{1+s}$ duality pairing. Thus the corresponding generalized stress is
	\begin{equation}\label{eq:stressintro}
		\sigma(u)=\Ci e(u)+\kappa (-\Delta)^{s/2}\big(\Ci (-\Delta)^{s/2}e(u)\big).
	\end{equation}
	
	\subsection{Main results}
	Put $t=1+s$ and
	\[
	X=\widetilde H^t(\Om;\R^3)=\overline{C_c^\infty(\Om;\R^3)}^{H^t(\R^3)}.
	\]
	We note that some useful fractional Sobolev spaces will be introduced in the next section.
	For $\Ci\in\mathfrak E$, we consider the exterior problem
	\begin{equation}\label{eq:linearproblemintro}
		P_{\Ci}u=0\quad\text{in }\Om,\quad u-g\in X.
	\end{equation}
	Here the exterior condition is global, rather than a boundary trace in the classical setting. The energy form is
	\begin{equation}\label{eq:bilinearintro}
		\mathcal B_{\Ci}(u,v)=\int_{\R^3}\Ci e(u):e(v)\dd x+\kappa\int_{\R^3}\Ci (-\Delta)^{s/2}e(u):(-\Delta)^{s/2}e(v)\dd x.
	\end{equation}
	On the quotient space $$\mathcal X=H^{1+s}(\R^3;\R^3)/X,$$ we define the associated Dirichlet-to-Neumann map by
	\begin{equation}\label{eq:DNintro}
		\ip{\Lambda_{\Ci}[g]}{[h]}=\mathcal B_{\Ci}(u_g,h).
	\end{equation}
	For $g,h\in C_c^\infty(\Oe;\R^3)$ this gives the explicit exterior formula
	\begin{align}
		\ip{\Lambda_{\Ci}g}{h}&=\int_{\Oe}h\cdot\left[\A_\infty g+\kappa (-\Delta)^{s/2}\A_{\Ci}(-\Delta)^{s/2}u_g\right]\dd x,\label{eq:DNexteriorintro}\\
		(-\Delta)^{s/2}\A_{\Ci}(-\Delta)^{s/2}u_g&=-\Div (-\Delta)^{s/2}\big(\Ci e((-\Delta)^{s/2}u_g)\big),\notag
	\end{align}
	where $\A_\infty=\A_{\Ci_\infty}$. These expressions are initially understood in distributions. Their restriction to $\Oe$ is smooth for smooth exterior inputs, as shown in Section~\ref{sec:sparsedata}. We write $\Lambda_{\Ci}g$ instead of $\Lambda_{\Ci}[g]$ when the representatives are specified. In the isotropic case we use $P_{\lambda,\mu}$, $\mathcal B_{\lambda,\mu}$, and $\Lambda_{\lambda,\mu}$.
	
	We now state a theorem regarding the unique determination of the elastic tensor $\Ci$.
	\begin{theorem}\label{thm:mainlinear}
		Let $0<s<1$, and let $\Om\subset\R^3$ be a bounded domain with smooth boundary. Suppose $\Ci_1,\Ci_2\in\mathfrak E$ have the same known constant exterior tensor. Let $W_1,W_2\subset\Oe$ be arbitrary nonempty open sets. If
		\begin{equation}\label{eq:linearhyp}
			\Lambda_{\Ci_1}g|_{W_2}=\Lambda_{\Ci_2}g|_{W_2}
			\quad\text{for all }g\in C_c^\infty(W_1;\R^3),
		\end{equation}
		then $\Ci_1=\Ci_2$ almost everywhere in $\Om$.
	\end{theorem}
	
	The above theorem yields the following uniqueness result for the Lam\'e coefficients in the isotropic case.
	\begin{corollary}\label{cor:mainisotropic}
		Let $\Om$, $s$, and the exterior open sets $W_1,W_2$
		be as in Theorem~\ref{thm:mainlinear}.
		Suppose that $(\lambda_j,\mu_j)\in\mathfrak A$, $j=1,2$.
		If the partial DN maps agree on $W_2$ for all input
		$g\in C_c^\infty(W_1;\R^3)$, then
		$\lambda_1=\lambda_2$ and $\mu_1=\mu_2$
		almost everywhere in $\Om$.
	\end{corollary}
	
	The next two theorems concern isotropic tensors and sparse measurements. We write $K_j=\lambda_j+2\mu_j/3$ for the bulk moduli. In addition to the \(L^\infty\) regularity, we assume that the contrasts \(\mu_1-\mu_2\) and \(K_1-K_2\) admit continuous representatives in \(\Omega\).
	\begin{theorem}\label{thm:mainoneinput}
		Let $0<s<1$ and $(\lambda_j,\mu_j)\in\mathfrak A$ satisfy
		\[
		\mu_1\geq\mu_2,\quad K_1\geq K_2\quad\text{in }\Om,
		\]
		with continuous contrasts as above. Fix $g\in C_c^\infty(W_1;\R^3)$ with $\Div g\not\equiv0$. If \(\Lambda_1g=\Lambda_2g\) on a nonempty open set \(W_2\subset\Omega_e\), then \(\lambda_1=\lambda_2\) and \(\mu_1=\mu_2\) almost everywhere in \(\Omega\).
	\end{theorem}
	
	For a point measurement, fix $x_0\in\Oe$, a nonzero vector $a\in\R^3$, and a nonempty bounded open set $W\Subset\Oe$ with $x_0\notin\overline W$. For smooth inputs in $W$, the exterior Neumann data is smooth near $x_0$, even when the interior tensor is only bounded. We define
	\begin{equation}\label{eq:pointintro}
		M_j^a(g)=a\cdot(\Lambda_jg)(x_0).
	\end{equation}
	Its rigorous point-source formulation is given in Section~\ref{sec:sparsedata}.
	
	We next show that both Lam\'e coefficients can be uniquely determined from scalar measurements at a fixed exterior point
	by varying the exterior input.
	
	\begin{theorem}\label{thm:mainpoint}
		Under the ordering and continuous-contrast conditions of Theorem~\ref{thm:mainoneinput}, if
		\[
		M_1^a(g)=M_2^a(g)
		\quad\text{for all }g\in C_c^\infty(W;\R^3),
		\]
		then $\lambda_1=\lambda_2$ and $\mu_1=\mu_2$ almost everywhere in $\Om$.
	\end{theorem}
	
	\begin{remark}
		These two theorems establish uniqueness from two types of data:
		measurements on an exterior open set generated by a single fixed input,
		and scalar measurements at a fixed exterior point generated by all
		admissible inputs. When the shear modulus is known,
		Corollary~\ref{cor:sparseknownshear} also yields uniqueness without
		an ordering assumption, provided that the contrast in the bulk modulus
		is continuous and compactly supported in $\Om$.
	\end{remark}	
	
	The above results concern the recovery of coefficients in the linear elasticity operator. We now consider a nonlinear extension involving higher-order terms in the constitutive relation between stress and strain. To formulate the corresponding inverse problem, we introduce the local quadratic elastic stress studied in~\cite{Li}. For $G=\nabla u$ and $E=(G+G^T)/2$, set
	\begin{align}
		N_{\lambda,\mu,A,B,C}(G)
		={}&\frac\lambda2|G|^2I+\lambda(\tr G)G
		+\mu(G^TG+GG^T+G^2)\notag\\
		&+AE^2+B\big(\tr(E^2)I+2(\tr E)E\big)
		+C(\tr E)^2I.\label{eq:nonlinearstressintro}
	\end{align}
	Here $A,B,C$ are scalar functions of $x$, and $|G|^2=\tr(G^TG)$. We give the cubic energy explicitly in Section~\ref{sec:nonlinear}.
	Our model combines a local nonlinear part with a fractional linear part, as in~\cite{Li}. More precisely, we consider
	\begin{equation}\label{eq:nonlinearintro}
		P_{\lambda,\mu}u-\Div N_{\lambda,\mu,A,B,C}(\nabla u)=0\quad\text{in }\Om,
		\quad u-g\in X.
	\end{equation}
	For small data, there is a unique small solution near $u=0$, and its dependence on the exterior data is analytic. Its nonlinear DN map is
	\begin{equation}\label{eq:nonlinearDNintro}
		\ip{\Lambda^{\rm nl}_{\lambda,\mu,A,B,C}[g]}{[h]}
		=\mathcal B_{\lambda,\mu}(u_g,h)
		+\int_\Om N_{\lambda,\mu,A,B,C}(\nabla u_g):\nabla h\dd x.
	\end{equation}
	The second term is required for independence of the representative $h$. It vanishes for exterior test functions, so the measured exterior Neumann data is again the fractional part of $P_{\lambda,\mu}u_g$, plus the common known local term.
	
	We are now ready to state the main uniqueness result for the simultaneous recovery of the linear and nonlinear elastic coefficients.
	\begin{theorem}\label{thm:mainnonlinear}
		Let $1/2\leq s<1$, let $(\lambda_j,\mu_j)\in\mathfrak A$, and let $A_j,B_j,C_j\in L^\infty(\Om)$, $j=1,2$. If the nonlinear DN maps agree on $W_2$ for all $g\in C_c^\infty(W_1;\R^3)$ satisfying
		\[
		\|g\|_{H^{1+s}(\R^3)}<\varepsilon_0,
		\]
		where $\varepsilon_0>0$ is chosen so that both small-data solution maps are well-defined, then
		\[
		\lambda_1=\lambda_2,\quad\mu_1=\mu_2,\quad A_1=A_2,\quad B_1=B_2,\quad C_1=C_2\quad\text{almost everywhere in }\Om.
		\]
	\end{theorem}
	
	There are two major improvements relative to the corresponding recovery results in the earlier work~\cite{Li}. First, an unknown variable reciprocal elastic tensor occurs in both the local and the nonlocal principal terms. The isotropic corollary determines both variable Lam\'e parameters. Second, all three nonlinear coefficients $A,B,C$ are recovered simultaneously, whereas $B$ is prescribed in~\cite{Li}. Our approach mainly relies on an entanglement principle, a freezing argument at Lebesgue points and Runge approximation of suitably selected interior fields.
	
	\subsection{Connections with earlier literature}\label{sec:literature}
	The classical inverse problem for isotropic elasticity seeks to recover the Lam\'e coefficients from the displacement-to-traction map associated with $\A_{\lambda,\mu}u=0$ in $\Om$. Nakamura and Uhlmann~\cite{NUboundary} studied the determination of boundary values of the coefficients and their derivatives. Their three-dimensional uniqueness result~\cite{NU94}, as corrected in~\cite{NU03}, requires a smallness condition on derivatives of the shear modulus. Eskin and Ralston~\cite{ER} obtained further uniqueness results under additional assumptions on the Lam\'e parameters.
	
	In two dimensions, Imanuvilov and Yamamoto~\cite{IY} proved global uniqueness for smooth Lam\'e coefficients from full boundary data. For partial boundary data in three dimensions, Imanuvilov et al.~\cite{IUY} established uniqueness when the shear moduli are constant and the first Lam\'e coefficients agree on the inaccessible part of the boundary.
	
	Chen et al.~\cite{CJLT} studied simultaneous recovery of smooth Lam\'e coefficients in three-dimensional elasticity under
	structural assumptions on the shear modulus, including axisymmetry, additive or multiplicative separation on product
	domains, and quasianalyticity in a fixed direction. Recent preprints by OpenAI~\cite{OpenAI} and Diao and
	Durdiev~\cite{DDunique} report global uniqueness from the full displacement-to-traction map under strong convexity assumptions. Diao and Durdiev~\cite{DDstable} also report logarithmic stability for certain classes of smooth coefficients. These works concern local second-order elasticity systems, whereas the present work addresses a nonlocal operator of order $2+2s$ with bounded measurable elastic coefficients and exterior measurements.
	
	For fractional equations, Ghosh et al.~\cite{GSU} established uniqueness for the fractional Schr\"odinger inverse problem by combining unique continuation with Runge approximation. Ghosh et al.~\cite{GLX} extended this approach to fractional powers of known variable-coefficient elliptic operators. Covi et al.~\cite{CMRU} studied local linear differential perturbations of noninteger powers of the Laplacian. These works demonstrate the role of unique continuation and Runge approximation in fractional inverse problems, but do not directly address \eqref{eq:mainoperator}, where the unknown elasticity tensor also enters the nonlocal principal term.
	
	The regularity required of unknown coefficients depends on the structure of the governing operator. R\"uland and Salo~\cite{RS} established uniqueness and logarithmic stability results for low-regularity potentials in the fractional
	Schr\"odinger equation. Railo and Zimmermann~\cite{RZ} developed a corresponding low-regularity theory for a two-point fractional conductivity model.
	
	Another useful tool in fractional inverse problems is the entanglement principle. Feizmohammadi et al.~\cite{FKU}
	established this principle for suitable families of fractional powers of the Laplace--Beltrami operator on closed Riemannian manifolds. Feizmohammadi and Lin~\cite{FL} proved a Euclidean version for sufficiently decaying distributions. We use their result for compactly supported distributions.
	
	The work most closely related to ours is that of Li~\cite{Li}, who studied linear and nonlinear inverse problems for a mixed local--fractional Lam\'e operator with known constant coefficients in its fractional part. Our model extends this framework by allowing the unknown elasticity tensor to enter both the local and fractional parts of the linear operator, while retaining the quadratic local stress considered in~\cite{Li}. Covi et al.~\cite{CDHS} studied a different fractional elasticity model based on a two-point fractional gradient. Their uniqueness result for variable Lam\'e coefficients requires additional assumptions, including agreement of the Poisson ratios throughout the whole space and a common constant exterior background. Their operator has order $2s$, in contrast to the order $2+2s$ of \eqref{eq:mainoperator}. Scott~\cite{Scott} studied fractional powers of the constant-coefficient Lam\'e--Navier operator and their associated extension formulations.
	
	Nonlinear inverse problems in elasticity have also received considerable attention. In local elastodynamics, de Hoop
	et al.~\cite{dHUW} used nonlinear wave interactions to recover elastic parameters. Uhlmann and Zhai~\cite{UZ21,UZ24,UZ26}
	obtained further recovery results for nonlinear elastic waves, including the determination of density. For scalar nonlocal equations, Covi et al.~\cite{CLY} studied nonlinear local differential perturbations of higher-order fractional Schr\"odinger equations using higher-order linearization. The vector-valued quadratic gradient terms considered here require the additional estimates and polarization identities developed in
	Section~\ref{sec:nonlinear}.
	
	The role of sparse exterior measurements has also been investigated. Ghosh et al.~\cite{GRSU} proved uniqueness and
	reconstruction for a scalar potential from a single nonzero exterior input and measurements on an exterior open set.
	R\"uland~\cite{Rsingle} established logarithmic stability for the single-input problem under additional regularity and
	support assumptions. Harrach and Lin~\cite{HLpoint} obtained uniqueness from measurements at a fixed exterior point with
	inputs varying in a disjoint exterior open set. Related point measurement problems for semilinear biharmonic
	equations were studied by Fu et al.~\cite{FLLZ}.
	
	The rest of this paper is organized as follows. Section~\ref{sec:preliminaries} reviews the necessary background. In Section~\ref{sec:linear}, we prove the tensor theorem and its isotropic corollary, establish the Runge approximation, and treat both one-input and one-point measurements. Section~\ref{sec:nonlinear} establishes the well-posedness for small exterior data and demonstrates simultaneous nonlinear recovery via higher-order linearization and suitable polynomial tests. Finally, Section~\ref{sec:conclusion} provides concluding remarks and discusses possible extensions.
	
	\section{Preliminaries}\label{sec:preliminaries}
	
	\subsection{Sobolev spaces}
	Let us start by recalling the definition of the $L^2$ based fractional Sobolev spaces and the fractional Laplacian $(-\Delta)^s$. For any $s\in \R$, we denote by $H^s(\R^n)$ the \emph{fractional Sobolev space} of order $s$, which can be characterized as 
	\[
	H^s(\R^n)\vcentcolon = \{u\in\tempered(\R^n)\,;\,\langle D\rangle^s u\in L^2(\R^n)\}.
	\]
	Here, $\tempered(\R^n)$ stands for the space of tempered distributions and $\langle D\rangle^s$ is the Bessel potential operator of order $s$, which is the Fourier multiplier with symbol $\langle \xi\rangle^s=(1+|\xi|^2)^{s/2}$. The scale $H^s(\R^n)$, $s\in\R$, are Hilbert spaces, when we endow them with the natural inner product induced by the norm
	\begin{equation*}
		\|u\|_{H^s(\R^n)}\vcentcolon = \|\langle D\rangle^s u\|_{L^2(\R^n)}.
	\end{equation*}
	For $s\geq0$, a simple estimate and Plancherel's theorem give the norm equivalence
	\begin{equation}\label{eq: equivalent norm Hs}
		\|u\|_{H^s(\R^n)}=\Big(\|u\|^2_{L^2(\R^n)}+\|(-\Delta)^{s/2}u\|^2_{L^2(\R^n)}\Big)^{1/2}.
	\end{equation}
	
	Next, let us introduce some useful local versions of the global fractional Sobolev spaces $H^s(\R^n)$. For any open set $U\subset\R^n$ and $s\in \R$, we introduce the Hilbert spaces
	\[
	\begin{split}
		\widetilde{H}^s(U)&\vcentcolon ={\rm closure\,\, of}\,\, C_c^\infty(U)\,\, {\rm in}\,\, H^s(\R^n),\\
		H^s(U)& \vcentcolon = \{u|_U\,:\, u\in H^s(\R^n)\},\\
		H_0^s(U)&\vcentcolon={\rm closure\,\, of}\,\, C_c^\infty(U)\,\, {\rm in}\,\, H^s(U).
	\end{split}
	\]
	As usual, we endow $H^s(\Omega)$ with the corresponding quotient norm
	\[
	\|u\|_{H^s(U)}=\inf\{\|w\|_{H^s(\R^n)}:\, w\in H^s(\R^n), w|_U=u\}.
	\]   
	We note that, vector-valued spaces are defined componentwise. The space $X=\widetilde H^{1+s}(\Om;\R^3)$ has its global Sobolev norm. Its dual is denoted by $X^*$. For $[g]\in\mathcal X=H^{1+s}(\R^3;\R^3)/X$, its norm is
	\begin{equation}\label{eq:dualquotientnorms}
		\|[g]\|_{\mathcal X}=\inf_{\psi\in X}\|g+\psi\|_{H^{1+s}}.
	\end{equation}
	We refer to \cite{GSU,RS} for more details on fractional Sobolev spaces.
	
	We also introduce the restriction and extension operators that will be used in the Runge argument. Since $\partial\Om$ is smooth, the restriction
	\[
	R_\Om:H^1(\R^3;\R^3)\longrightarrow H^1(\Om;\R^3)
	\]
	is bounded and has a bounded right inverse $E_\Om$. For $F_2\in(H^1(\Om;\R^3))^*$, we define $Z_2=R_\Om^*F_2$ by
	\begin{equation}\label{eq:compact-dual-extension}
		\ip{Z_2}{z}=\ip{F_2}{R_\Om z},\quad z\in H^1(\R^3;\R^3).
	\end{equation}
	Then $Z_2\in H^{-1}(\R^3;\R^3)$ with $\supp Z_2\subset\overline\Om$ and \begin{equation}\label{eq:dualextensionbound}
		\|Z_2\|_{H^{-1}}\leq\|R_\Om\|\|F_2\|_{(H^1(\Om))^*}.
	\end{equation}
	Moreover, we have
	\[
	\ip{F_2}{h}=\ip{Z_2}{E_\Om h},\quad h\in H^1(\Om;\R^3),
	\]
	so $Z_2=0$ implies $F_2=0$.
	
	\subsection{Fractional operators and elastic energy}
	The \emph{fractional Laplacian} $(-\Delta)^s$, $s\geq 0$, can be defined for $u\in\tempered(\R^n)$ via
	\begin{equation}\label{eq: frac lap}
		(-\Delta)^s u=\mathcal F^{-1}(|\xi|^{2s}\mathcal F u),
	\end{equation}
	whenever the right hand side makes sense, where $\mathcal Fu$ denotes the transform of $u$. Clearly, formula \eqref{eq: frac lap} shows that the fractional Laplacian $(-\Delta)^{s/2}$ is the homogeneous counterpart of the Bessel potential operator $\langle D\rangle^s$. The fractional Laplacian commutes with constant-coefficient derivatives. In particular, $(-\Delta)^{s/2}:H^{1+s}(\R^3)\to H^1(\R^3)$ is bounded.
	
	For symmetric matrices $E\in \operatorname{Sym}(3)$, the trace/deviatoric decomposition gives
	\begin{equation}\label{eq:tensorpositive}
		E:\Ci_{\lambda,\mu}E=2\mu\Big|E-\frac{\tr E}{3}I\Big|^2+\big(\lambda+2\mu/3\big)(\tr E)^2.
	\end{equation}
	Hence \eqref{eq:admissible} implies $E:\Ci E\geq c_1|E|^2$. The whole-space Korn identity is
	\begin{equation}\label{eq:Korn}
		2\norm{e(v)}_2^2=\norm{\nabla v}_2^2+\norm{\Div v}_2^2.
	\end{equation}
	It follows directly by Fourier transform. To justify the compact-support estimate that will be used later, we take a ball $B_R=\{x\in\R^3: |x|<R\}$ containing $\overline\Om$. If $v\in X$, then $v|_\Om\in H^1_0(\Om;\R^3)$ and each component of $\nabla v$ belongs to $H^s(\R^3)$ and is supported in $\overline\Om$. The fractional Poincar\'e inequality for functions supported in $\overline\Om$ gives
	\[
	\|\nabla v\|_2^2\leq C\|(-\Delta)^{s/2}\nabla v\|_2^2.
	\]
	Indeed, this follows from the Gagliardo representation of the homogeneous $H^s$ seminorm by integrating $|\nabla v(x)-\nabla v(y)|^2/|x-y|^{3+2s}$ over $x\in\Om$ and $y\in B_{3R}\setminus B_{2R}$, where $\nabla v(y)=0$. The local Poincar\'e inequality also controls $\|v\|_2$ by $\|\nabla v\|_2$, since $v|_\Om\in H^1_0(\Om;\R^3)$ and $v=0$ outside $\overline\Om$. Finally, the Fourier definition of $H^{1+s}$ bounds its norm by a constant times $\|v\|_2+\|\nabla v\|_2+\|(-\Delta)^{s/2}\nabla v\|_2$. Thus, we can get
	\begin{equation}\label{eq:poincare}
		\|v\|_{H^{1+s}}^2\leq C_{\Om,s}\|(-\Delta)^{s/2}\nabla v\|_2^2,\quad v\in X.
	\end{equation}
	
	\begin{lemma}\label{lem:Fourierkernel}
		Let $L$ be a differential operator on $\R^3$ with constant-coefficient acting on $m$-component vectors, and let $M(\xi)\in\mathbb C^{m\times m}$ be its polynomial Fourier symbol. Suppose that $M(\xi)$ is invertible for all $\xi\ne0$. If $v\in L^2(\R^3;\R^m)$ and $Lv=0$ as distributions, then $v=0$.
	\end{lemma}
	
	\begin{proof}
		Plancherel's theorem gives $\widehat v\in L^2$. Note that $M$ is a matrix of polynomials. Fourier transform of $Lv=0$ gives $M\widehat v=0$ as a distribution, and therefore as a locally integrable function almost everywhere. For $\xi\ne0$ we multiply this equality by $[M(\xi)]^{-1}$ and obtain $\widehat v(\xi)=0$. We conclude that $\widehat v=0$ and thus $v=0$ in $L^2$.
	\end{proof}
	For a matrix $M$, set $\operatorname{sym}M=(M+M^T)/2$, and for a symmetric matrix $E$, set $\operatorname{dev}E=E-(\tr E/3)I$. For vectors $\eta,\xi$, write $(\eta\otimes\xi)_{ij}=\eta_i\xi_j$. Denote by $\operatorname{Sym}_0(3):=\{E\in\operatorname{Sym}(3):\tr E=0\}$. For a vector field $V$, we write
	\[
	\mathcal D V:=\operatorname{dev}e(V)=e(V)-\frac13(\Div V)I.
	\]
	Taking Fourier transform, we obtain
	\[
	\widehat{\mathcal D V}(\xi)=iD(\xi)\widehat V(\xi),
	\quad D(\xi)\eta=\operatorname{sym}(\eta\otimes\xi)
	-\frac{\eta\cdot\xi}{3}I.
	\]
	For each fixed real $\xi$, the symbol maps $\R^3$ to $\operatorname{Sym}_0(3)$. A direct computation shows that 
	\begin{equation}\label{eq:devsymbol}
		\big|\operatorname{sym}(\eta\otimes\xi)-\tfrac{\eta\cdot\xi}{3}I\big|^2=\tfrac12|\eta|^2|\xi|^2+\tfrac16|\eta\cdot\xi|^2\geq \tfrac12|\eta|^2|\xi|^2.
	\end{equation}
	Hence, $D(\xi)$ is injective whenever $\xi\ne0$. If $\operatorname{dev}e(V)=0$, the Fourier transform of $V$ is supported at zero, hence $V$ is a polynomial distribution. If $V$ is compactly supported, or belongs to $L^2$, this forces $V=0$.
	
	We next compute the symbol of the constant reference elasticity operator. By definition,
	\[
	(\A_\infty V)_i=-\sum_{j,k,l=1}^3(\Ci_\infty)_{ijkl}\,\partial_j e(V)_{kl}.
	\]
	Using the minor symmetry $(\Ci_\infty)_{ijlk}=(\Ci_\infty)_{ijkl}$, we obtain
	\begin{align*}
		(\A_\infty V)_i=-\frac12\sum_{j,k,l}(\Ci_\infty)_{ijkl}\bigl(\partial_j\partial_lV_k+\partial_j\partial_kV_l\bigr)=-\sum_{j,k,l}(\Ci_\infty)_{ijkl}\partial_j\partial_lV_k.
	\end{align*}
	Hence, the Fourier symbol of $\A_\infty$ is the matrix
	\begin{equation}\label{eq:referenceacoustic}
		\Gamma^\infty(\xi)_{ik}=\sum_{j,l}(\Ci_\infty)_{ijkl}\xi_j\xi_l.
	\end{equation}
	For $\eta\in\R^3$, a direct computation based on the minor symmetries and positivity gives
	\begin{align}
		\eta\cdot\Gamma^\infty(\xi)\eta
		&=\Ci_\infty\operatorname{sym}(\eta\otimes\xi):
		\operatorname{sym}(\eta\otimes\xi)\notag\\
		&\geq\frac{c_0}{2}\big(|\eta|^2|\xi|^2+(\eta\cdot\xi)^2\big)
		\geq\frac{c_0}{2}|\eta|^2|\xi|^2.\label{eq:acousticpositive}
	\end{align}
	Thus $\Gamma^\infty(\xi)$ is invertible for $\xi\ne0$, and Lemma~\ref{lem:Fourierkernel} applies to $\A_\infty$.
	
	\subsection{Entanglement and unique continuation property}
	We introduce a special case of Feizmohammadi--Lin~\cite[Theorem 1.2]{FL} required later.
	
	\begin{proposition}\label{prop:entanglement}
		Let $O\subset\R^3$ be nonempty, bounded, and open. Suppose $z_1,z_2\in H^{-r}(\R^3)$ are compactly supported, vanish on $O$, and satisfy
		\[
		b_1(-\Delta)^{\alpha_1}z_1+b_2(-\Delta)^{\alpha_2}z_2=0\quad\text{on }O,
		\]
		where $b_1,b_2\ne0$, the exponents are positive nonintegers, and $\alpha_1-\alpha_2\notin\frac12\mathbb Z$. Then $z_1=z_2=0$ in $\R^3$.
	\end{proposition}
	
	We next focus on the following exponents
	\begin{equation}\label{eq:twoexponents}
		\alpha_1=s,\quad\alpha_2=s/2,\quad s/2\in(0,1/2),
	\end{equation}
	and apply Proposition~\ref{prop:entanglement} separately to the components of vector-valued distributions. 
	
	We also introduce the following unique continuation property (UCP), which can be found in Ghosh, Salo, and Uhlmann~\cite[Theorem~1.2]{GSU}.
	\begin{proposition}\label{prop:fractionalUCP}
		Let $0<\alpha<1$ and $z\in H^{-r}(\R^3)$ for some $r\in\R$. If $(-\Delta)^\alpha z= z=0$ in a nonempty open set $O$, then
		$z=0$ in $\R^3$. The statement also holds componentwise for vector- and matrix-valued distributions.
	\end{proposition}
	\begin{remark}
		There is no compact-support assumption in Proposition~\ref{prop:fractionalUCP}.  Compact support was imposed in Proposition~\ref{prop:entanglement} as a convenient sufficient condition for the decay assumption of the multi-power entanglement theorem.
	\end{remark}
	
	\subsection{Compactly supported sources and tensor identification}\label{sec:rough-tensors}
	Recall the elasticity symmetries and positivity assumption in \eqref{eq:generaladmissible}, the operator \eqref{eq:mainoperator}, and its form \eqref{eq:bilinearintro}. We write
	\begin{equation}\label{eq:Kdecomposition}
		\A_{\Ci}=\A_\infty+\K_{\Ci},\quad \K_{\Ci}u=-\Div\big((\Ci-\Ci_\infty)e(u)\big).
	\end{equation}
	Here $\langle\K_{\Ci}u,\phi\rangle=\int_\Om (\Ci-\Ci_\infty)e(u):e(\phi)\dd x$. For $u\in H^1(\R^3;\R^3)$ and $\phi\in H^1(\R^3;\R^3)$, we have
	\[
	|\ip{\K_{\Ci}u}{\phi}|\leq\|\Ci-\Ci_\infty\|_\infty\|e(u)\|_2\|e(\phi)\|_2.
	\]
	In particular,
	\begin{equation}\label{eq:rough-compact-source}
		\|\K_{\Ci}u\|_{H^{-1}}\leq C\|\Ci-\Ci_\infty\|_\infty\|u\|_{H^1},\quad \supp(\K_{\Ci}u)\subset\overline\Om.
	\end{equation}
	For $v\in H^{1+s}$, we may take $u=(-\Delta)^{s/2}v\in H^1$. Although $(-\Delta)^{s/2}v$ need not be compactly supported, $\K_{\Ci}(-\Delta)^{s/2}v$ is supported in $\overline\Om$.
	
	The constant-coefficient operator $\A_\infty$ commutes with the fractional Laplacian. Therefore, in distributions,
	\begin{equation}\label{eq:Pdecomp}
		P_{\Ci}u=\A_{\Ci}u+\kappa (-\Delta)^s\A_\infty u+\kappa (-\Delta)^{s/2}\K_{\Ci}(-\Delta)^{s/2}u.
	\end{equation}
	All terms in \eqref{eq:Pdecomp} are defined on $H^{1+s}(\R^3;\R^3)$ with values in $H^{-1-s}(\R^3;\R^3)$. Indeed, $\A_\infty u\in H^{s-1}$ and applying $(-\Delta)^s$ gives an element of $H^{-1-s}$. The last term follows from
	\eqref{eq:rough-compact-source} and the bounded map $(-\Delta)^{s/2}:H^{-1}\to H^{-1-s}$. This is the decomposition
	used to apply Proposition~\ref{prop:entanglement} to exterior equations. We will also need the following local identification
	lemma for measurable tensors.
	\begin{lemma}\label{lem:roughidentification}
		Let $H\in L^\infty(\Om)$ have the elasticity symmetries in \eqref{eq:generaladmissible}, without a positivity assumption. If
		\begin{equation}\label{eq:rough-local-operator-identity}
			\int_\Om He(f):e(\phi)\dd x=0
			\quad\text{for all }f,\phi\in C_c^\infty(\Om;\R^3),
		\end{equation}
		then $H=0$ almost everywhere in $\Om$.
	\end{lemma}
	\begin{proof}
		Let $x_0$ be a common Lebesgue point of all components of $H$, and choose $0<r<\operatorname{dist}(x_0,\partial\Om)$. For $f,\phi\in C_c^\infty(B_1;\R^3)$, set
		\[
		f_r(x)=r f((x-x_0)/r),\quad \phi_r(x)=r\phi((x-x_0)/r).
		\]
		The factors $r$ cancel the derivative factor $r^{-1}$, so $e(f_r)(x_0+ry)=e(f)(y)$ and $e(\phi_r)(x_0+ry)=e(\phi)(y)$.
		Substituting into \eqref{eq:rough-local-operator-identity}, changing variables $x=x_0+ry$, and dividing by the Jacobian $r^3$ gives
		\[
		\int_{B_1}H(x_0+ry)e(f)(y):e(\phi)(y)\dd y=0.
		\]
		Write $H_0=H(x_0)$. Let $r\to 0^+$. The Lebesgue-point property ensures that
		\begin{equation}\label{eq:frozen-local-identity}
			\int_{B_1}H_0e(f):e(\phi)\dd y=0,
			\quad f,\phi\in C_c^\infty(B_1;\R^3).
		\end{equation}
		
		The minor symmetry in the last two indices gives explicitly
		\begin{align*}
			\sum_{k,l}(H_0)_{ijkl}e(f)_{kl}=\frac12\sum_{k,l}(H_0)_{ijkl}
			\big(\partial_l f_k+\partial_k f_l\big)=\sum_{k,l}(H_0)_{ijkl}\partial_l f_k.
		\end{align*}
		Thus \eqref{eq:frozen-local-identity} is equivalent to
		\[
		(\A_{H_0}f)_i=-\sum_{j,k,l}(H_0)_{ijkl}\partial_j\partial_l f_k=0
		\quad\text{in }\mathcal D'(B_1),
		\quad f\in C_c^\infty(B_1;\R^3).
		\]
		We fix $\xi,\eta\in\R^3$ and choose $\chi\in C_c^\infty(B_1)$ equal to $1$ near $0$. For $f_k(y)=\tfrac12\eta_k^2(\xi\cdot y)\chi(y)$,
		\[
		\partial_j\partial_l f_k(0)=\eta_k\xi_j\xi_l,\quad
		0=(\A_{H_0}f)_i(0)=-\sum_{j,k,l}(H_0)_{ijkl}\eta_k\xi_j\xi_l.
		\]
		Taking $\eta=\ee_k$ identifies each entry of the acoustic matrix
		\begin{equation}\label{eq:acoustic-zero}
			\Gamma_H(\xi)_{ik}:=\sum_{j,l}(H_0)_{ijkl}\xi_j\xi_l=0, \quad i,k=1,2,3,\ \xi\in\R^3.
		\end{equation}
		
		We differentiate this quadratic polynomial, and define
		\begin{equation}\label{eq:acoustic-polarization}
			M_{ik;jl}=\tfrac12\partial_{\xi_j}\partial_{\xi_l}\Gamma_H(\xi)_{ik}
			=\tfrac12\big((H_0)_{ijkl}+(H_0)_{ilkj}\big).
		\end{equation}
		Index permutation gives
		\[
		M_{il;jk}=\tfrac12\big((H_0)_{ijlk}+(H_0)_{iklj}\big),\quad
		M_{ij;kl}=\tfrac12\big((H_0)_{ikjl}+(H_0)_{iljk}\big).
		\]
		Using the minor symmetry in the last pair, we obtain
		\begin{align*}
			M_{ik;jl}+M_{il;jk}-M_{ij;kl}
			&=\tfrac12\big[(H_0)_{ijkl}+(H_0)_{iljk}
			+(H_0)_{ijkl}+(H_0)_{ikjl}\\
			&\hspace{10mm}-(H_0)_{ikjl}-(H_0)_{iljk}\big]
			=(H_0)_{ijkl}.
		\end{align*}
		Hence, we can get
		\begin{equation}\label{eq:acoustic-inversion}
			(H_0)_{ijkl}=M_{ik;jl}+M_{il;jk}-M_{ij;kl}.
		\end{equation}
		The acoustic polynomial is zero by \eqref{eq:acoustic-zero}, so all its second derivatives $M$ vanish. Formula~\eqref{eq:acoustic-inversion} yields $H_0=0$. We conclude that $H=0$ almost everywhere in $\Om$ since almost every point is a common Lebesgue point.
	\end{proof}

	In the isotropic case $H=\Ci_{p,q}$, the same argument leads to
	\begin{equation}\label{eq:rough-isotropic-test}
		q(x_0)|\xi|^2\eta+(p(x_0)+q(x_0))\xi(\xi\cdot\eta)=0.
	\end{equation}
	A nonzero choice $\eta\perp \xi$ first gives $q(x_0)= 0$. Then a nonzero choice $\eta= \xi$ gives $p(x_0)= 0$.
	
	\section{The linear problem: well-posedness and  recovery of coefficient}\label{sec:linear}
	In this section, we establish the well-posedness of the linear exterior problem, prove a Runge approximation property that allows smooth fields compactly supported in $\Omega$ to be approximated in $H^1(\Omega)$ by solutions of the linear equation, and obtain uniqueness results for the recovery of the elastic coefficients from partial and sparse exterior measurements.

	\subsection{Well-posedness and the DN map}
	We first work with $\Ci\in\mathfrak E$. The form \eqref{eq:bilinearintro} is symmetric and bounded on $H^{1+s}\times H^{1+s}$:
	\begin{equation}\label{eq:Bbounded}
		|\mathcal B_{\Ci}(u,v)|\leq C\norm u_{H^{1+s}}\norm v_{H^{1+s}}.
	\end{equation}
	Positivity, \eqref{eq:Korn}, and \eqref{eq:poincare} give
	\begin{equation}\label{eq:Bcoercive}
		\mathcal B_{\Ci}(v,v)
		\geq c\big(\norm{e(v)}_2^2+\kappa\norm{(-\Delta)^{s/2}e(v)}_2^2\big)
		\geq c'\norm v_{H^{1+s}}^2\quad(v\in X).
	\end{equation}
	We state the following well-posedness result for the linear problem $P_{\Ci}u=f$ in $\Om$.	
	\begin{proposition}\label{prop:direct}
		For $f\in X^*$ and $g\in H^{1+s}(\R^3;\R^3)$, there is a unique $u\in H^{1+s}(\R^3;\R^3)$ with $u-g\in X$ satisfying
		\[
		\mathcal B_{\Ci}(u,\phi)=\ip f\phi, \quad \phi\in X.
		\]
		This is the weak formulation of $P_{\Ci}u=f$ in $\Om$ with exterior value $g$. When $f=0$ it is exactly \eqref{eq:linearproblemintro}.
		Moreover,
		\begin{equation}\label{eq:directestimate}
			\norm u_{H^{1+s}}\leq C\big(\norm f_{X^*}+\norm g_{H^{1+s}}\big).
		\end{equation}
		
	\end{proposition}
	\begin{proof}
		Set $u=g+r$ and define the functional
		\[
		\ell_g(\phi)=\ip f\phi-\mathcal B_{\Ci}(g,\phi),\quad \phi\in X.
		\]
		By \eqref{eq:Bbounded}, we have
		\[
		\|\ell_g\|_{X^*}\leq\|f\|_{X^*}+C_B\|g\|_{H^{1+s}}.
		\]
		The restriction of $\mathcal B_{\Ci}$ to $X\times X$ is bounded and coercive by \eqref{eq:Bcoercive}. The Lax--Milgram theorem therefore gives a unique $r\in X$ such that
		\[
		\mathcal B_{\Ci}(r,\phi)=\ell_g(\phi)\quad(\phi\in X),\quad
		\|r\|_X\leq c_B^{-1}\big(\|f\|_{X^*}+C_B\|g\|_{H^{1+s}}\big).
		\]
		By adding $g$ into the above inequality, we can derive the estimate \eqref{eq:directestimate}.
	\end{proof}
	
	For the homogeneous problem, the DN map in \eqref{eq:DNintro} is independent of both representatives. Indeed, if $g'=g+\psi$ with $\psi\in X$, then $g'+X=g+X$. The weak equation and the admissible affine space are the same, so uniqueness gives $u_{g'}=u_g$. If $h'=h+\phi$ with $\phi\in X$, then
	\[
	\mathcal B_{\Ci}(u_g,h')-\mathcal B_{\Ci}(u_g,h)
	=\mathcal B_{\Ci}(u_g,\phi)=0.
	\]
	Moreover, the direct estimate and boundedness of the form give
	\[
	|\ip{\Lambda_{\Ci}[g]}{[h]}|
	\leq C\|g\|_{H^{1+s}}\|h\|_{H^{1+s}}.
	\]
	Taking the infimum over representatives of each class proves that $\Lambda_{\Ci}:\mathcal X\to\mathcal X^*$ is bounded. Since $u_h-h\in X$, symmetry also gives
	\begin{equation}\label{eq:DNsym}
		\ip{\Lambda_{\Ci}[g]}{[h]}
		=\mathcal B_{\Ci}(u_g,u_h)
		=\ip{\Lambda_{\Ci}[h]}{[g]}.
	\end{equation}
	Testing the DN map against $h\in C_c^\infty(\Oe;\R^3)$ gives the restriction of $P_{\Ci}u_g$ to $\Oe$. Recalling that $\Ci=\Ci_\infty$ and $u_g=g$ on $\Omega_2$, it follows from\eqref{eq:Pdecomp} that
	\begin{equation}\label{eq:DNformal}
		\Lambda_{\Ci}g|_{\Oe}
		=\A_\infty g+\kappa\big((-\Delta)^s\A_\infty u_g+(-\Delta)^{s/2}\K_{\Ci}(-\Delta)^{s/2}u_g\big)|_{\Oe}.
	\end{equation}
	The local term $\A_\infty g$ is independent of the interior coefficients. 
	
	Let $u_j$ solve the homogeneous problem with tensor $\Ci_j\in\mathfrak E$ and exterior data $g_j$. In the first DN pairing we can replace $g_2$ by $u_2$ since $u_2-g_2\in X$. In the second pairing, symmetry first exchanges $g_1$ and $g_2$, and then allows us to write $\ip{\Lambda_2 g_1}{g_2}=\mathcal B_{\Ci_2}(u_1,u_2)$. Subtracting the two forms and using the common exterior tensor gives
	\begin{align}
		\ip{(\Lambda_1-\Lambda_2)g_1}{g_2}
		={}&\int_\Om(\Ci_1-\Ci_2)e(u_1):e(u_2)\dd x\notag\\
		&+\kappa\int_\Om(\Ci_1-\Ci_2)(-\Delta)^{s/2}e(u_1):(-\Delta)^{s/2}e(u_2)\dd x.
		\label{eq:Alessandrini}
	\end{align}
	
	\subsection{Unique continuation and Runge approximation}
	Before establishing a useful Runge approximation property, we first prove the following unique continuation property for  $P_{\Ci}v=0$.
	\begin{lemma}\label{lem:exterior}
		Let $\Ci\in\mathfrak E$, $v\in X$, and let $W\subset\Oe$ be nonempty and open. If $P_{\Ci}v=0$ on $W$, then $v=0$ on $\R^3$.
	\end{lemma}
	\begin{proof}
		After shrinking $W$, we can take it to be bounded.
		The local term $\A_{\Ci}v$ in \eqref{eq:Pdecomp} vanishes on $W$. Hence
		\begin{equation}\label{eq:UCPidentity}
			(-\Delta)^sz_1+(-\Delta)^{s/2}z_2=0\quad\text{on }W,
			\quad z_1=\A_\infty v,\quad z_2=\K_{\Ci}(-\Delta)^{s/2}v.
		\end{equation}
		Both sources have support in $\overline\Om$. For $z_1$, locality gives the support and the order of $\A_\infty$ gives $z_1\in H^{s-1}\subset H^{-1}$. For $z_2$, use $(-\Delta)^{s/2}v\in H^1$ and \eqref{eq:rough-compact-source}. Proposition~\ref{prop:entanglement} and \eqref{eq:twoexponents} imply $z_1=z_2=0$ globally.
		By \eqref{eq:acousticpositive}, the symbol of $\A_\infty$ is invertible away from zero. Lemma~\ref{lem:Fourierkernel}, applied to $v\in X\subset L^2$, now gives $v=0$, as desired.
	\end{proof}
	
	We now establish the following Runge-type approximation, which is also of interest in control theory.
	
	\begin{proposition}
		\label{prop:jointRunge}
		Let $\Ci\in\mathfrak E$, and let $W\subset\Oe$ be a nonempty and open set.
		If $u_g$ is the weak solution of $P_{\Ci}u_g=0$ in $\Om$ with
		$u_g-g\in X$, then
		\begin{equation}\label{eq:joint-Runge-set}
			\left\{\big(u_g-g,\ R_\Om((-\Delta)^{s/2}u_g)\big):
			g\in C_c^\infty(W;\R^3)\right\}
		\end{equation}
		is dense in $X\times H^1(\Om;\R^3)$, with its product norm.
	\end{proposition}
	\begin{proof}
		Write $P=P_{\Ci}$ and $\K=\K_{\Ci}$. Let \(F_1\in X^*\) and \(F_2\in(H^1(\Omega;\mathbb{R}^3))^*\) vanish on the set in \eqref{eq:joint-Runge-set}. Let $Z_2=R_\Om^*F_2\in H^{-1}(\R^3)$ be
		the compactly supported extension in \eqref{eq:compact-dual-extension}.
		Because $(-\Delta)^{s/2}:H^{1+s}(\R^3)\to H^1(\R^3)$ is bounded, the functional $\phi\mapsto\ip{Z_2}{(-\Delta)^{s/2}\phi}$ is bounded on $X$. By Proposition~\ref{prop:direct}, there is a unique $v\in X$ solving
		\begin{equation}\label{eq:joint-Runge-adjoint}
			\mathcal B_{\Ci}(v,\phi)=\ip{F_1}{\phi}+\ip{Z_2}{(-\Delta)^{s/2}\phi},
			\quad \phi\in X.
		\end{equation}
		For $r_g=u_g-g$, using the equation for $v$, we can obtain
		\begin{align*}
			0&=\ip{F_1}{r_g}+\ip{Z_2}{(-\Delta)^{s/2}u_g}\\
			&=\mathcal B_{\Ci}(v,r_g)-\ip{(-\Delta)^{s/2}Z_2}{r_g}
			+\ip{(-\Delta)^{s/2}Z_2}{u_g}\\
			&=\mathcal B_{\Ci}(v,r_g)+\ip{(-\Delta)^{s/2}Z_2}{g}\\
			&=-\mathcal B_{\Ci}(v,g)+\ip{(-\Delta)^{s/2}Z_2}{g}.
		\end{align*}
		The last equality uses symmetry and
		$\mathcal B_{\Ci}(u_g,v)=0$. Using the arbitrariness of \(g\in C_c^\infty(W;\R^3)\), we obtain 
		$$Pv-(-\Delta)^{s/2}Z_2=0\quad\text{on }W.$$
		The local term
		$\A_{\Ci}v$ vanishes on $W$ since $v\in X$. The compact-source
		decomposition in Subsection~\ref{sec:rough-tensors} consequently yields
		\begin{equation}\label{eq:joint-Runge-entanglement}
			\kappa (-\Delta)^s(\A_\infty v)
			+(-\Delta)^{s/2}\big(\kappa\K (-\Delta)^{s/2}v-Z_2\big)=0\quad\text{on }W.
		\end{equation}
		Both sources belong to $H^{-1}(\R^3)$ and have support in
		$\overline\Om$. Applying the entanglement property in Proposition~\ref{prop:entanglement}, with exponents $s$ and $s/2$, on a nonempty bounded open subset of $W$, we can get
		\[
		\A_\infty v=0,\quad \kappa\K (-\Delta)^{s/2}v-Z_2=0
		\quad\text{on }\R^3.
		\]
		Since $v\in X\subset L^2$, Lemma~\ref{lem:Fourierkernel} and \eqref{eq:acousticpositive} imply $v=0$ from the first equality. The second equality then gives $Z_2=0$. Equation~\eqref{eq:joint-Runge-adjoint}
		now gives $F_1=0$, and the surjectivity of $R_\Om$ gives $F_2=0$.
		The set in \eqref{eq:joint-Runge-set} is a linear subspace by linearity of the exterior problem. The Hahn--Banach theorem therefore proves the stated density.
	\end{proof}
	
	\begin{corollary}\label{prop:runge}
		For any $\Ci\in\mathfrak E$ and nonempty open $W\subset\Oe$, the set
		\begin{equation}\label{eq:RungeSet}
			\mathcal R_W=\{u_g-g:g\in C_c^\infty(W;\R^3)\}
		\end{equation}
		is dense in $X$.
	\end{corollary}
	\begin{proof}
		Given $f\in X$, apply Proposition~\ref{prop:jointRunge} to the pair $(f,0)$. The first component of the approximating sequence converges to $f$ in $X$.
	\end{proof}

	\subsection{Proof of the tensor determination theorem}
	In this subsection, we are devoted to proving Theorem~\ref{thm:mainlinear} and Corollary~\ref{cor:mainisotropic}, respectively.
	\begin{proof}[Proof of Theorem~\ref{thm:mainlinear}]
		Fix $g\in C_c^\infty(W_1;\R^3)$, and let $u_j$ be the solutions for the tensors $\Ci_j$ with exterior data $g$. Write $\K_j=\K_{\Ci_j}$ and put
		\[
		w=u_1-u_2\in X,\quad Z=\K_1(-\Delta)^{s/2}u_1-\K_2(-\Delta)^{s/2}u_2.
		\]
		Since $(-\Delta)^{s/2}u_j\in H^1$ and the coefficient contrasts are bounded and supported in $\overline\Om$, $Z\in H^{-1}(\R^3)$ has that support. Equality of the measurements and \eqref{eq:DNformal} give
		\begin{equation}\label{eq:entangledcomparison}
			(-\Delta)^s(\A_\infty w)+(-\Delta)^{s/2}Z=0\quad\text{on }W_2.
		\end{equation}
		By locality, $\A_\infty w\in H^{s-1}\subset H^{-1}$ also has support in $\overline\Om$. Apply Proposition~\ref{prop:entanglement} on a nonempty bounded open subset of $W_2$. It gives $\A_\infty w=Z=0$ globally. Applying Lemma~\ref{lem:Fourierkernel} and \eqref{eq:acousticpositive}, we have $w=0$.
		
		Using $u_1=u_2$, let $u_g$ denote the common solution, set $H=\Ci_1-\Ci_2$, and define $\A_Hv=-\Div(H e(v))$. Since $w=0$ and $Z=0$, the fractional contributions cancel when the two interior equations are subtracted. We therefore obtain
		\begin{equation}\label{eq:localopzero}
			\A_Hu_g=0\quad\text{in }\Om.
		\end{equation}
		Given $f\in C_c^\infty(\Om;\R^3)$, Corollary~\ref{prop:runge} supplies $g_n\in C_c^\infty(W_1;\R^3)$ such that $u_{g_n}-g_n\to f$ in $X$. Since $g_n=0$ in $\Om$, it follows that $u_{g_n}|_\Om\to f$ in $H^1(\Om)$. For any $\phi\in C_c^\infty(\Om;\R^3)$,
		\[
		0=\int_\Om He(u_{g_n}):e(\phi)\dd x\longrightarrow\int_\Om He(f):e(\phi)\dd x.
		\]
		Indeed, the convergence $u_{g_n}|_\Om\to f$ in $H^1(\Om;\R^3)$ implies $e(u_{g_n})\to e(f)$ in $L^2(\Om;\R^{3\times3})$.
		For each fixed $\phi\in C_c^\infty(\Om;\R^3)$, boundedness of $H$ and the Cauchy--Schwarz inequality give
		\begin{align*}
			\Big|\int_\Om H\bigl(e(u_{g_n})-e(f)\bigr):e(\phi)\,\dd x\Big|&\leq \|H\|_{L^\infty(\Om)}
			\|e(u_{g_n})-e(f)\|_{L^2(\Om)} \|e(\phi)\|_{L^2(\Om)}\longrightarrow 0.
		\end{align*}
		Passing to the limit therefore yields
		\[
		\int_\Om He(f):e(\phi)\,\dd x=0 \quad\text{for all }f,\phi\in C_c^\infty(\Om;\R^3).
		\]
		Moreover, $H=\Ci_1-\Ci_2$ belongs to $L^\infty(\Om)$ and inherits the minor and major symmetries of the two elasticity tensors.
		Thus all conditions of Lemma~\ref{lem:roughidentification} are satisfied, and we conclude that $H=0$ almost everywhere in $\Om$.
	\end{proof}
	
	\begin{proof}[Proof of Corollary~\ref{cor:mainisotropic}]
		The admissibility conditions on $(\lambda_j,\mu_j)$ ensure that $\Ci_{\lambda_j,\mu_j}\in\mathfrak E$, $j=1,2$, with the same
		known exterior tensor. Theorem~\ref{thm:mainlinear} therefore gives
		\[
		\Ci_{\lambda_1,\mu_1}=\Ci_{\lambda_2,\mu_2}\quad\text{almost everywhere in }\Om.
		\]
		Fix a point $x\in\Om$ where this tensor equality holds. By \eqref{eq:tensor}, we have
		\[
		(\lambda_1(x)-\lambda_2(x))(\tr E)I+2(\mu_1(x)-\mu_2(x))E=0\quad\text{for every }E\in\operatorname{Sym}(3).
		\]
		Taking $E=\operatorname{diag}(1,-1,0)$, which is nonzero and trace-free, gives $2(\mu_1(x)-\mu_2(x))E=0,$ and hence $\mu_1(x)=\mu_2(x)$. Next, taking $E=I$ yields
		\[
		\bigl(3(\lambda_1(x)-\lambda_2(x))+2(\mu_1(x)-\mu_2(x))\bigr)I=0.
		\]
		Using the equality of the shear moduli, we obtain $\lambda_1(x)=\lambda_2(x)$. Since the tensor equality holds
		almost everywhere, both Lam\'e coefficients agree almost everywhere in $\Om$.
	\end{proof}

	\begin{remark}\label{rem:anisotropy}
		The anisotropy in Theorem~\ref{thm:mainlinear} is material anisotropy: $\Ci$ is a fourth-order tensor acting on symmetric strains. Reciprocity is the major symmetry $C_{ijkl}=C_{klij}$. The metric and the componentwise Euclidean fractional Laplacian are fixed. Thus this should be distinguished from the second-order conductivity tensor, or an unknown metric, in the anisotropic Calder\'on problem. For elastic invariance in other formulations, see~\cite{IS}. 
	\end{remark}

	\subsection{One input and one observation point}\label{sec:sparsedata}
	The single-measurement result of Ghosh, R\"uland, Salo, and Uhlmann~\cite{GRSU} uses a multiplication identity for the scalar
	potential. Here the elastic contrasts satisfy differential identities. We use ordering or a known shear modulus to deduce uniqueness from them.
	
	Suppose two tensors have equal exterior Neumann data on $W_2$ for one $g\in C_c^\infty(W_1;\R^3)$. For this input the comparison in \eqref{eq:entangledcomparison} gives $u_1=u_2=u$ and $Z=0$ globally. If $H=\Ci_1-\Ci_2$, then
	\[
	Z=(\K_1-\K_2)(-\Delta)^{s/2}u=\A_H(-\Delta)^{s/2}u.
	\]
	Subtracting the interior equations gives the other identity. Thus
	\begin{equation}\label{eq:sparsecommon}
		\A_Hu=0\quad\text{in }\Om,\quad \A_H(-\Delta)^{s/2}u=0\quad\text{on }\R^3.
	\end{equation}
	Here $u$ is supported in $\overline\Om\cup\supp g$.
	
	We apply Proposition~\ref{prop:fractionalUCP} with $\alpha=s/2$. If $z$ and $(-\Delta)^{s/2}z$ vanish on a nonempty open set,
	then $z=0$ globally. The compactly supported distributions used in the subsequent analysis belong to $H^{-r}(\R^3)$ for sufficiently large $r$, so the proposition applies componentwise.
	
	We are now in a position to prove Theorem~\ref{thm:mainoneinput}.
	
	\Needspace{6\baselineskip}
	\begin{proof}[Proof of Theorem~\ref{thm:mainoneinput}]
		Let $q=\mu_1-\mu_2$ and $b=K_1-K_2$ denote the nonnegative continuous representatives in $\Om$. Using \eqref{eq:tensor} and \eqref{eq:tensorpositive} for  $H=\Ci_1-\Ci_2$,  we obtain
		\[
		H E=2q\operatorname{dev}E+b(\tr E)I,\quad HE:E=2q|\operatorname{dev}E|^2+b(\tr E)^2.
		\]
		
		By density of $C_c^\infty(\Om;\R^3)$ in $X$ and continuity of the $H^{-1}$--$H^1$ pairing, the first identity in
		\eqref{eq:sparsecommon} holds against every test in $X$. Testing with $r=u-g\in X$, and using $e(r)=e(u)$ in $\Om$, gives
		\[
		\int_\Om He(u):e(u)\,\dd x=0.
		\]
		Testing the second identity with
		$(-\Delta)^{s/2}u\in H^1(\R^3;\R^3)$ similarly yields
		\[
		\int_\Om He((-\Delta)^{s/2}u):e((-\Delta)^{s/2}u)\,\dd x=0.
		\]
		Here we used that $g=0$ near $\overline\Om$ and $H=0$ almost everywhere in $\Oe$. Thus
		\begin{equation}\label{eq:sparseenergy}
			\begin{aligned}
				0&=\int_\Om\big(2q|\operatorname{dev}e(u)|^2+b|\Div u|^2\big)\dd x,\\
				0&=\int_\Om\big(2q|\operatorname{dev}e((-\Delta)^{s/2}u)|^2+b|\Div((-\Delta)^{s/2}u)|^2\big)\dd x.
			\end{aligned}
		\end{equation}
		All integrands are nonnegative. If $q>0$ at some point, continuity ensures the existence of a nonempty open ball $O\Subset\Om$ and $c>0$ with $q\geq c$ on $O$. Thus
		\[
		\operatorname{dev}e(u)=\operatorname{dev}e((-\Delta)^{s/2}u)=0\quad\text{a.e. on }O.
		\]
		Note that the field $z=\operatorname{dev}e(u)$ is compactly supported and 
		$$(-\Delta)^{s/2}z=\operatorname{dev}e((-\Delta)^{s/2}u),$$ Proposition~\ref{prop:fractionalUCP} gives $z=0$ globally. Equation~\eqref{eq:devsymbol} then forces $u=0$, contradicting the assumption on exterior data. Hence $q=0$.
		
		If $b$ were positive somewhere, the same positivity argument would give $$\Div u=(-\Delta)^{s/2}\Div u=0$$ on an open ball. Proposition~\ref{prop:fractionalUCP} gives $\Div u=0$ globally, contradicting $\Div u=\Div g\not\equiv0$ in the exterior. Thus $b=0$. Finally, $\lambda_1-\lambda_2=b-2q/3=0$, and the proof is finished.
	\end{proof}
	
	We now turn to the recovery of the Lam\'e coefficients from scalar measurements at a fixed exterior point.
	We first justify the point observation in \eqref{eq:pointintro}. For $0<\beta<1$ let
	\[
	k_\beta(z)=-c_{3,\beta}|z|^{-3-2\beta}.
	\]
	Here $c_{3,\beta}>0$ is the normalization constant for $(-\Delta)^\beta$, given by $c_{3,\beta}=\frac{4^\beta\Gamma(\frac32+\beta)}{\pi^{3/2}|\Gamma(-\beta)|}.$
	Let $T\in H^{-1}(\R^3)$ be supported in $\overline\Om$, let $B\Subset\Oe$, and choose $\chi\in C_c^\infty(\R^3)$ equal to $1$ near $\overline\Om$ with support disjoint from $\overline B$. For $\psi\in C_c^\infty(B)$, the integral formula for the fractional Laplacian gives
	\[
	\chi(y)(-\Delta)^\beta\psi(y)=\int_B \chi(y)k_\beta(y-x)\psi(x)\dd x,
	\]
	where the kernel multiplied by $\chi$ is extended by zero near the diagonal. The map $x\mapsto\chi(\cdot)k_\beta(\cdot-x)$ is smooth from $B$ into $H^1(\R^3)$. We can therefore insert $\chi$ into $\ip{T}{(-\Delta)^\beta\psi}$ and interchange the pairing with the integral in $x$. By symmetry of $k_\beta$ this yields, on $B$,
	\begin{equation}\label{eq:offdiagonalkernel}
		(-\Delta)^\beta T(x)=\ip{T}{\chi(\cdot)k_\beta(x-\cdot)},\quad x\in B.
	\end{equation}
	The formula holds componentwise. For $|\gamma|\leq m$,
	\begin{align}
		\sup_{x\in B}|\partial_x^\gamma(-\Delta)^\beta T(x)|&\leq\|T\|_{H^{-1}}\sup_{x\in B}
		\|\chi(\cdot)\partial_x^\gamma k_\beta(x-\cdot)\|_{H^1}\notag\\
		&\leq C_{\beta,m,\chi,B}\|T\|_{H^{-1}}.
		\label{eq:offdiagonalbound}
	\end{align}
	
	For $\phi\in X$, take $T_1=\A_\infty\phi$ and $T_2=\K_{\Ci}(-\Delta)^{s/2}\phi$. By locality of $\A_\infty$ and \eqref{eq:rough-compact-source},
	\[
	\supp T_j\subset\overline\Om,\quad
	\|T_1\|_{H^{-1}}+\|T_2\|_{H^{-1}}\leq C\|\phi\|_X.
	\]
	Using $\A_{\Ci}\phi=0$ on $B$, the decomposition \eqref{eq:Pdecomp}, together with \eqref{eq:offdiagonalbound}
	applied to $T_1$ with $\beta=s$ and to $T_2$ with $\beta=s/2$, yields
	\begin{equation}\label{eq:sparsepointsmooth}
		\|P_{\Ci}\phi\|_{C^m(B)}=\kappa\|(-\Delta)^sT_1+(-\Delta)^{s/2}T_2\|_{C^m(B)}
		\leq C_{B,m}\|\phi\|_X.
	\end{equation}
	For a smooth exterior input $g$, write $u_g=g+r_g$. On $\Oe$, we have
	\[
	\Lambda_{\Ci}g=\A_\infty g+\kappa (-\Delta)^s\A_\infty g+\kappa (-\Delta)^{s/2}\K_{\Ci}(-\Delta)^{s/2}g+P_{\Ci}r_g.
	\]
	The constant-coefficient fractional term belongs to $H^m(\R^3)$ for every $m$ since $g\in C_c^\infty(\Oe;\R^3)$, and is therefore smooth by Sobolev embedding. The last two terms are smooth by \eqref{eq:offdiagonalkernel}--\eqref{eq:sparsepointsmooth}. This also gives smoothness of $P_{\Ci}g$ on $\Oe$, using the same formula with $r_g$ set to zero. In particular, $\Lambda_{\Ci}g$ has a well-defined value at $x_0$.
	
	Choose a ball $B$ containing $x_0$ with $\overline B\subset\Oe\setminus\overline W$. The functional
	\[
	\ell_{x_0,a}(\phi)=-a\cdot(P_{\Ci}\phi)(x_0),\quad \phi\in X,
	\]
	is bounded by \eqref{eq:sparsepointsmooth}, with $\|\ell_{x_0,a}\|_{X^*}\leq C|a|$. Applying the Lax--Milgram theorem, we obtain a unique $r_{\Ci}^a\in X$ satisfying
	\begin{equation}\label{eq:sparsepointstate}
		\mathcal B_{\Ci}(r_{\Ci}^a,\phi)=-a\cdot(P_{\Ci}\phi)(x_0),\quad \phi\in X.
	\end{equation}
	In particular, $\|r_{\Ci}^a\|_X\leq C|a|$.
	
	Set $U_{\Ci}^a=a\delta_{x_0}+r_{\Ci}^a$. Away from $x_0$, the fractional Laplacian of the Dirac mass has the explicit expression
	\begin{equation}\label{eq:fractionaldelta}
		(-\Delta)^{s/2}(a\delta_{x_0})(x)=-c_{3,s/2}\,a|x-x_0|^{-3-s}.
	\end{equation}
	It is smooth on a neighborhood of $\overline\Om$. Define the contrast stress using this smooth function on $\Om$ and extend that stress by zero. Its negative divergence satisfies
	\[
	\K_{\Ci}(-\Delta)^{s/2}(a\delta_{x_0})
	=-\Div\big((\Ci-\Ci_\infty)e((-\Delta)^{s/2}(a\delta_{x_0}))\big)
	\in H^{-1}(\R^3),
	\]
	with support in $\overline\Om$.
	The tensor is constant near $x_0$, so the local action on $a\delta_{x_0}$ is given by $\A_\infty$. Define its full image in distributions by
	\[
	P_{\Ci}(a\delta_{x_0})
	=\A_\infty(a\delta_{x_0})+\kappa (-\Delta)^s\A_\infty(a\delta_{x_0})
	+\kappa (-\Delta)^{s/2}\K_{\Ci}(-\Delta)^{s/2}(a\delta_{x_0})
	\]
	and put $P_{\Ci}U_{\Ci}^a=P_{\Ci}(a\delta_{x_0})+P_{\Ci}r_{\Ci}^a$. To compute the action of the perturbation term, let $\phi\in C_c^\infty(\R^3\setminus\{x_0\};\R^3)$ and choose $\chi\in C_c^\infty(\R^3\setminus\{x_0\})$ equal to $1$ near $\overline\Om$. By duality, followed by the major symmetry of $\Ci-\Ci_\infty$ and \eqref{eq:offdiagonalkernel}, we obtain
	\begin{align*}
		\ip{(-\Delta)^{s/2}\K_{\Ci}(-\Delta)^{s/2}(a\delta_{x_0})}{\phi}&=\int_\Om(\Ci-\Ci_\infty)
		e((-\Delta)^{s/2}(a\delta_{x_0})): e((-\Delta)^{s/2}\phi)\dd x\\
		&=\ip{\K_{\Ci}(-\Delta)^{s/2}\phi}{\chi(-\Delta)^{s/2}(a\delta_{x_0})}\\
		&=a\cdot\big((-\Delta)^{s/2}\K_{\Ci}(-\Delta)^{s/2}\phi\big)(x_0).
	\end{align*}
	The same evaluation rule holds for the two constant-coefficient terms by symmetry and commutation of $\A_\infty$ and $(-\Delta)^s$. Also, $\A_{\Ci}\phi$ agrees with $\A_\infty\phi$ near $x_0$. Hence,
	\[
	\ip{P_{\Ci}(a\delta_{x_0})}{\phi}=a\cdot(P_{\Ci}\phi)(x_0),
	\quad \phi\in C_c^\infty(\R^3\setminus\{x_0\};\R^3).
	\]
	In particular, for $\phi\in C_c^\infty(\Om;\R^3)$, \eqref{eq:sparsepointstate} gives
	\begin{align*}
		\ip{P_{\Ci}U_{\Ci}^a}{\phi}=\mathcal B_{\Ci}(r_{\Ci}^a,\phi)+\ip{P_{\Ci}(a\delta_{x_0})}{\phi}=-a\cdot(P_{\Ci}\phi)(x_0)+a\cdot(P_{\Ci}\phi)(x_0)=0.
	\end{align*}
	Thus $P_{\Ci}U_{\Ci}^a=0$ in $\Om$ as a distribution.
	
	For completeness, we relate $U_{\Ci}^a$ to smooth inputs. Choose $\rho\in C_c^\infty(B_1(0))$ with $\rho\geq0$ and
	$\int_{\R^3}\rho\,\dd x=1$. For sufficiently small $\varepsilon>0$, define
	\[
	\rho_\varepsilon(x)=\varepsilon^{-3}\rho \big((x-x_0)/\varepsilon\big),\quad g_\varepsilon=a\rho_\varepsilon.
	\]
	Then $\supp\rho_\varepsilon\subset B_\varepsilon(x_0)\subset B$, and $g_\varepsilon\to a\delta_{x_0}$ in
	$\mathcal D'(\R^3;\R^3)$ as $\varepsilon\to0$. The corresponding solution of the exterior problem is written as $g_\varepsilon+r_\varepsilon$, where
	\[
	\mathcal B_{\Ci}(r_\varepsilon,\phi)=-\mathcal B_{\Ci}(g_\varepsilon,\phi)=-\int\rho_\varepsilon(y)a\cdot(P_{\Ci}\phi)(y)\dd y,\quad \phi\in X.
	\]
	The last equality uses symmetry and the smooth representation of $P_{\Ci}\phi$ on the support of $g_\varepsilon$. Subtracting \eqref{eq:sparsepointstate} and using \eqref{eq:sparsepointsmooth} with $m=1$, we obtain
	\begin{align*}
		\big|\mathcal B_{\Ci}(r_\varepsilon-r_{\Ci}^a,\phi)\big|\leq |a|\int\rho_\varepsilon(y)|y-x_0|
		\|\nabla P_{\Ci}\phi\|_{L^\infty(B)}\dd y\leq C|a|\varepsilon\|\phi\|_X.
	\end{align*}
	Taking $\phi=r_\varepsilon-r_{\Ci}^a$ and using coercivity, we obtain
	\begin{equation}\label{eq:pointregularization}
		\|r_\varepsilon-r_{\Ci}^a\|_X\leq C|a|\varepsilon.
	\end{equation}
	For a fixed $g\in C_c^\infty(W;\R^3)$, symmetry of the DN map gives
	\[
	\ip{\Lambda_{\Ci}g}{g_\varepsilon}=\ip{\Lambda_{\Ci}g_\varepsilon}{g}=\mathcal B_{\Ci}(r_\varepsilon+ g_\varepsilon,g)
	=\mathcal B_{\Ci}(r_\varepsilon,g)+\int\rho_\varepsilon(y)a\cdot(P_{\Ci}g)(y)\dd y.
	\]
	The left-hand side converges to $M_{\Ci}^a(g)$ by exterior smoothness. On the right-hand side, using \eqref{eq:pointregularization} and the smoothness of $P_{\Ci}g$ near $x_0$, we obtain
	\begin{equation}\label{eq:sparsepointreciprocity}
		M_{\Ci}^a(g)=\mathcal B_{\Ci}(r_{\Ci}^a,g)+a\cdot(P_{\Ci}g)(x_0)=\mathcal B_{\Ci}(r_{\Ci}^a,g)+\ip{P_{\Ci}(a\delta_{x_0})}{g}
		=\ip{P_{\Ci}U_{\Ci}^a}{g}.
	\end{equation}
	This identity can be viewed as a vector-valued analogue of the point-source construction in Harrach and Lin~\cite{HLpoint}.
	
	We now prove uniqueness from scalar measurements at a fixed exterior point.	
	
	\begin{proof}[Proof of Theorem~\ref{thm:mainpoint}]
		Let $U_j=a\delta_{x_0}+r_j$ be the solutions constructed above for $\Ci_j$, and write $P_j=P_{\Ci_j}$ and $\K_j=\K_{\Ci_j}$. Equality of the point data for all inputs and \eqref{eq:sparsepointreciprocity} give $P_1U_1=P_2U_2$ on $W$. Set $w=r_1-r_2\in X$. The the local terms $\A_{\Ci_j}U_j$ vanish on $W$. Moreover, $U_1-U_2=r_1-r_2=w$, so the difference of the constant-coefficient fractional terms is $\kappa(-\Delta)^s\A_\infty w$. Hence, one has
		\[
		(-\Delta)^s(\A_\infty w)+(-\Delta)^{s/2}Z=0\quad\text{on }W, \quad Z=\K_1(-\Delta)^{s/2}U_1-\K_2(-\Delta)^{s/2}U_2.
		\]
		The first source $\A_\infty w$ belongs to $H^{s-1}\subset H^{-1}$ and is supported in $\overline\Om$ by locality. For the second, $(-\Delta)^{s/2}r_j\in H^1$ and the fractional Laplacian of the common Dirac mass is smooth near $\overline\Om$. Thus $Z\in H^{-1}$ and is supported in $\overline\Om$. Proposition~\ref{prop:entanglement} gives $\A_\infty w=0$ and $Z=0$. By Lemma~\ref{lem:Fourierkernel} and \eqref{eq:acousticpositive}, $w=0$, so $U_1=U_2=:U$.
		
		Set $H=\Ci_1-\Ci_2$. Since $U$ is common, $Z=\A_H(-\Delta)^{s/2}U$, and the difference of the interior equations is $\A_HU+\kappa(-\Delta)^{s/2}Z=0$. This gives the counterparts of \eqref{eq:sparsecommon},
		\[
		\A_HU=0\quad\text{in }\Om,\quad \A_H(-\Delta)^{s/2}U=0\quad\text{on }\R^3.
		\]
		For the first identity, $U=r:=r_1=r_2$ near $\overline\Om$, and we test it against $r\in X$ by density in $X$. For the second, choose $\chi\in C_c^\infty(\R^3\setminus\{x_0\})$ equal to $1$ on a neighborhood of $\overline\Om$ and use $\chi(-\Delta)^{s/2}U$ as the global $H^1$ test. The term $\chi(-\Delta)^{s/2}r$ is in $H^1$ and $\chi(-\Delta)^{s/2}(a\delta_{x_0})$ is smooth and compactly supported. Since $\chi=1$ near the support of $H$, the strain of the test and the strain of $(-\Delta)^{s/2}U$ agree on that support. With the contrasts $q=\mu_1-\mu_2\geq0$ and $b=K_1-K_2\geq0$, we obtain the two nonnegative energy identities \eqref{eq:sparseenergy} with $U$ in place of $u$.
		
		The distributions $\operatorname{dev}e(U)$ and $\Div U$ are compactly supported and belong to $H^{-m}(\R^3)$ for every $m>5/2$, because $\delta_{x_0}\in H^{-\rho}(\R^3)$ for every $\rho>3/2$ and $r\in X$. Their defining derivatives commute with $(-\Delta)^{s/2}$. If $q$ is positive somewhere, it is bounded below by a positive constant on an interior ball. The two energy identities then give $\operatorname{dev}e(U)=(-\Delta)^{s/2}\operatorname{dev}e(U)=0$ on that ball. Applying Proposition~\ref{prop:fractionalUCP} and then \eqref{eq:devsymbol} gives $U=0$ globally. This contradicts $U=a\delta_{x_0}$ near $x_0$, so $q=0$.
		
		If $b$ is positive somewhere, the corresponding argument gives $\Div U=0$ globally. Near $x_0$, this divergence is $a\cdot\nabla\delta_{x_0}$, which is nonzero since it acts on a test function with gradient $a$ at $x_0$ by $-|a|^2$. Hence $b=0$. Together with $q=0$, this yields $\mu_1=\mu_2$ and $\lambda_1=\lambda_2$ almost everywhere in $\Om$.
	\end{proof}
	
	When the shear modulus is known, the following corollary gives uniqueness for $\lambda$ without an ordering assumption.
	\begin{corollary}\label{cor:sparseknownshear}
		Suppose $\mu$ is known and the continuous contrast $p=\lambda_1-\lambda_2$ has compact support in $\Om$. Either one smooth input with $\Div g\not\equiv0$ and its exterior Neumann data on an open set, or one scalar point-output functional for all inputs, determines $\lambda$ uniquely.
	\end{corollary}
	
	\begin{proof}
		The exterior comparison yields a common solution $V=u$ or $V=U$ satisfying \eqref{eq:sparsecommon}. Using $HE=p(\tr E)I,$
		these identities become
		\[
		\nabla(p\Div V)=0 \quad\text{in }\Om,\quad \nabla(p\Div(-\Delta)^{s/2}V)=0 \quad\text{on }\R^3.
		\]
		Extend both products by zero outside $\Om$. Using $\supp p\Subset\Om$, the two identities give
		\[
		\nabla(p\Div V)=\nabla(p\Div(-\Delta)^{s/2}V)=0 \quad\text{in }\mathcal D'(\R^3).
		\]
		Both products belong to $L^2(\R^3)$, and hence
		\[
		p\Div V=p\Div(-\Delta)^{s/2}V=0 \quad\text{almost everywhere on }\R^3.
		\] 
		Since $\supp p\Subset\Om$, we have
		\[
		F,G\in L^2(\R^3),\quad \nabla F=\nabla G=0 \quad\text{in }\mathcal D'(\R^3),
		\]
		and hence $F=G=0$.
		
		If $p\not\equiv0$, continuity gives a ball $O\Subset\Om$ with $|p|\geq c>0$ on $O$. Thus
		\[
		z:=\Div V=0,\quad (-\Delta)^{s/2}z=\Div(-\Delta)^{s/2}V=0 \quad\text{on }O.
		\]
		Proposition~\ref{prop:fractionalUCP} implies $z=0$ on $\R^3$. However,
		\[
		\Div V=
		\begin{cases}
			\Div g\not\equiv0
			& \text{in }\Oe,\quad V=u,\\
			a\cdot\nabla\delta_{x_0}\ne0
			& \text{near }x_0,\quad V=U.
		\end{cases}
		\]
		This contradiction proves $p=0$. This completes the proof.
	\end{proof}

	\section{The nonlinear problem: well-posedness and  recovery of coefficient}\label{sec:nonlinear}
	In this section, we establish the well-posedness of the nonlinear exterior problem for small data and prove uniqueness for the simultaneous recovery of the linear and nonlinear elastic coefficients using higher-order linearization and Runge approximation.

	\subsection{Quadratic stress and well-posedness of the nonlinear problem}
	The linear operator in this section is the isotropic specialization of the tensor model. We retain the local quadratic stress in~\cite[equation (7)]{Li}, with the notation of \eqref{eq:nonlinearstressintro}. Write
	\begin{equation}\label{eq:Nsplit}
		N(G)=N^{\rm geom}_{\lambda,\mu}(G)+S_{A,B,C}(E),\quad E=\operatorname{Sym}G=\tfrac12(G+G^T),
	\end{equation}
	where
	\begin{align}
		N^{\rm geom}_{\lambda,\mu}(G)&=\tfrac\lambda2|G|^2I+\lambda(\tr G)G+\mu(G^TG+GG^T+G^2),\label{eq:Ngeom}\\
		S_{A,B,C}(E)&=AE^2+B\big(\tr(E^2)I+2(\tr E)E\big)+C(\tr E)^2I.
		\label{eq:SABC}
	\end{align}
	
	The quadratic stress is generated by the following cubic energy density:
	\begin{equation}\label{eq:cubicenergy}
		\begin{aligned}
			W_3(x,G)=&\frac{\lambda(x)}{2}(\tr G)|G|^2+\mu(x)\tr(G^TG^2)\\
			&+\frac{A(x)}{3}\tr(E^3)+B(x)(\tr E)\tr(E^2)+\frac{C(x)}{3}(\tr E)^3.
		\end{aligned}
	\end{equation}
	For fixed $x$, we denote by $D_GW_3(x,G)$ the matrix gradient
	of $W_3$ with respect to $G$, defined by
	\[
	D_GW_3(x,G)=\Big(\frac{\partial W_3(x,G)}{\partial G_{ij}}\Big)_{i,j=1}^3.
	\]
	With this notation,
	\[
	D_GW_3(x,G)=N_{\lambda,\mu,A,B,C}(G).
	\]
	Indeed, differentiating the first two terms with respect to $G$ gives $\frac{\lambda}{2}|G|^2I+\lambda(\tr G)G$ and
	$\mu(G^TG+GG^T+G^2)$, respectively. For the second term, the directional derivative of $G:G^2$ in the direction $H$ is
	\[
	H:G^2+G:(HG+GH)=(G^2+GG^T+G^TG):H.
	\]
	For the last three terms, the variation of $E$ is $(H+H^T)/2$. Their gradients with respect to $E$ are symmetric, so their sum as a gradient with respect to $G$ is $AE^2+B(\tr(E^2)I+2(\tr E)E)+C(\tr E)^2I$. Thus, the total energy
	\[
	\mathcal E_{\lambda,\mu}(u)+\int_\Om W_3(x,\nabla u)\,\dd x
	\]
	has Euler--Lagrange equation $P_{\lambda,\mu}u-\Div N_{\lambda,\mu,A,B,C}(\nabla u)=0$ in $\Om$, in the weak sense used in this paper. The integral is well-defined for $u\in H^{1+s}(\R^3;\R^3)$ when $s\geq\frac12$, by \eqref{eq:embeddingL3} below and the boundedness of the coefficients.
	
	For $s\geq1/2$, the Sobolev embedding $H^{1/2}(\R^3)\hookrightarrow L^3(\R^3)$ applied to the first derivatives of $u\in H^{1+s}$ gives
	\begin{equation}\label{eq:embeddingL3}
		\|\nabla u\|_{L^3(\Om)}\leq C\|u\|_{H^{1+s}(\R^3)}.
	\end{equation}
	Then H\"older's inequality yields
	\begin{align}
		\left|\int_\Om d\,\partial_i u_j\,\partial_kv_l\,\partial_m\phi_n\dd x\right|&\leq\|d\|_\infty\|\nabla u\|_3\|\nabla v\|_3\|\nabla\phi\|_3\notag\\
		&\leq C\|d\|_\infty\|u\|_{H^{1+s}}\|v\|_{H^{1+s}}\|\phi\|_{H^{1+s}}.
		\label{eq:nonlinearestimate}
	\end{align}
	We define $\cN(u)=\Div N(\nabla u)$ as an element of $X^*$ by
	\[
	\ip{\cN(u)}{\phi}=-\int_\Om N(\nabla u):\nabla\phi\dd x,\quad \phi\in X.
	\]
	The finite sum of these estimates gives
	\begin{align}
		\|\cN(u)\|_{X^*}&\leq CM\|u\|_{H^{1+s}}^2,\notag\\
		\|\cN(u)-\cN(v)\|_{X^*}&\leq CM(\|u\|_{H^{1+s}}+\|v\|_{H^{1+s}})\|u-v\|_{H^{1+s}},
		\label{eq:NLbounds}
	\end{align}
	where $M:=\max\bigl\{\|\lambda\|_{L^\infty(\Om)},\,\|\mu\|_{L^\infty(\Om)},\,\|A\|_{L^\infty(\Om)},\,
	\|B\|_{L^\infty(\Om)},\,\|C\|_{L^\infty(\Om)}\bigr\}.$ The second inequality follows by writing $ab-cd=(a-c)b+c(b-d)$. Estimate \eqref{eq:nonlinearestimate} also bounds the bilinear polarization of $\cN$ from $H^{1+s}\times H^{1+s}$ to $X^*$. Thus $\cN$ is a continuous quadratic polynomial and is analytic.
	
	We now establish small-data well-posedness for the nonlinear exterior problem and analytic dependence on the exterior datum.
	\begin{proposition}\label{prop:nonlinearforward}
		Let $1/2\leq s<1$, $(\lambda,\mu)\in\mathfrak A$, and $A,B,C\in L^\infty(\Om)$. For sufficiently small $g\in H^{1+s}(\R^3;\R^3)$, there is a unique sufficiently small solution of \eqref{eq:nonlinearintro} with $u-g\in X$. This solution depends analytically on $g$ near zero.
	\end{proposition}
	\begin{proof}
		For $r\in X$, define $\mathscr G(g,r)\in X^*$ by
		\[
		\ip{\mathscr G(g,r)}{\phi}=\mathcal B_{\lambda,\mu}(g+r,\phi)-\ip{\cN(g+r)}{\phi}, \quad \phi\in X.
		\]
		The map $\mathscr G$ is analytic from $H^{1+s}\times X$ to $X^*$. Since $\mathrm d\cN(0)=0$, its derivative in $r$ at $(0,0)$ is $r\mapsto Pr|_{\Om}$, interpreted in $X^*$ through the bilinear form. This map is an isomorphism by Proposition~\ref{prop:direct}. The analytic implicit function theorem, see Deimling~\cite[Theorem~15.3]{Deimling},
		gives the assertion.
	\end{proof}
	
	Local uniqueness shows that the small solution depends only on $[g]\in\mathcal X$, since equivalent representatives give the same affine space $g+X$. The weak equation implies that \eqref{eq:nonlinearDNintro} vanishes when the test representative
	belongs to $X$, so it defines a functional on $\mathcal X$. The quotient $\mathcal X$ is isometrically identified with the
	orthogonal complement of $X$ in $H^{1+s}$. Taking orthogonal representatives of both $[g]$ and $[h]$, Proposition~\ref{prop:nonlinearforward}, the boundedness of $\mathcal B_{\lambda,\mu}$, and \eqref{eq:nonlinearestimate} show that $\Lambda^{\rm nl}_{\lambda,\mu,A,B,C}$ is analytic from a neighborhood of zero in $\mathcal X$ to $\mathcal X^*$.
	
	\subsection{Higher-order linearization and a distributional identity}
	For $g\in C_c^\infty(W_1;\R^3)$, let $u_{j,\varepsilon}$ be the solution corresponding to the variable coefficients $\lambda_j, \mu_j, A_j, B_j, C_j$ with exterior value $\varepsilon g$. At $\varepsilon=0$ the solution is zero. Differentiating the equation with respect to $\varepsilon$ at zero gives
	\[
	v_{j,g}=\left.\partial_\varepsilon u_{j,\varepsilon}\right|_{\varepsilon= 0},\quad
	P_jv_{j,g}=0\text{ in }\Om,\quad v_{j,g}-g\in X.
	\]
	For an exterior test function the nonlinear stress term in the DN map vanishes. Its first derivative is therefore
	\[
	\mathrm d\Lambda_j^{\rm nl}(0)[g]=\Lambda_{\lambda_j,\mu_j}g\quad\text{on }W_2.
	\]
	The equality of the first derivatives and Corollary~\ref{cor:mainisotropic} imply
	\begin{equation}\label{eq:firstrecovery}
		\lambda_1=\lambda_2=\lambda,\quad \mu_1=\mu_2=\mu \quad\text{a.e. in }\Om.
	\end{equation}
	Recalling that the Lam\'e parameters agree in $\Om$ and have the same prescribed values in $\Oe$, they agree almost everywhere on $\R^3$. Thus the two models share the same linear operator $P$, bilinear form $\mathcal B_{\lambda,\mu}$, and geometric stress
	$N^{\rm geom}_{\lambda,\mu}$.
	
	We continue to determine $A, B, C$ based on a second-order linearization. For symmetric matrices $E,H$,  we define the bilinear stress
	\begin{align}
		T_{A,B,C}(E,H)=A(EH+HE)+2B\big((\tr E)H+(\tr H)E+(E:H)I\big)+2C(\tr E)(\tr H)I.
		\label{eq:Tpolar}
	\end{align}
	Recall $E:H=\tr(EH)$. Direct polarization of \eqref{eq:SABC} gives
	\[
	T_{A,B,C}(E,H)=S_{A,B,C}(E+H)-S_{A,B,C}(E)-S_{A,B,C}(H).
	\]
	Similarly, we define
	\[
	T^{\rm geom}_{\lambda,\mu}(G,H)=N^{\rm geom}_{\lambda,\mu}(G+H)-N^{\rm geom}_{\lambda,\mu}(G)-N^{\rm geom}_{\lambda,\mu}(H).
	\]
	
	Choose $g_1,g_2\in C_c^\infty(W_1;\R^3)$ and take exterior value $\varepsilon_1g_1+\varepsilon_2g_2$. By uniqueness of the linear exterior problem, the two models have the same first derivatives $v_i$, $i=1,2$, satisfying the equation
	\[
	Pv_i=0 \quad\text{in }\Om,\quad v_i-g_i\in X.
	\] 
	Let $w_j=\left.\partial_{\varepsilon_1}\partial_{\varepsilon_2}u_j\right|_{(0,0)}\in X.$
	Clearly, we have $w_j\in X$. Differentiating \eqref{eq:nonlinearintro} with respect to $\varepsilon_1$ and $\varepsilon_2$ at $(0,0)$ yields
	\begin{equation}\label{eq:secondlinearization}
		\begin{aligned}
			Pw_j-\Div\Big(T^{\rm geom}_{\lambda,\mu}(\nabla v_1,\nabla v_2)+T_{A_j,B_j,C_j}(e(v_1),e(v_2))\Big)=0
			\quad\text{in }\Om.
		\end{aligned}
	\end{equation}
	
	For $h\in C_c^\infty(W_2;\R^3)$, differentiating the DN pairing twice gives
	\[
	\ip{\mathrm d^2\Lambda_j^{\rm nl}(0)[g_1,g_2]}{h}=\mathcal B_{\lambda,\mu}(w_j,h),
	\]
	because $\nabla h$ vanishes in $\Om$. The right-hand side is the distributional pairing of $Pw_j$ against $h$. Equality of the second exterior DN measurements therefore gives $P(w_1-w_2)=0$ on $W_2$. Since $w_1-w_2\in X$, Lemma~\ref{lem:exterior} implies
	$w_1=w_2$ in $\R^3$. Using $w_1=w_2$, subtracting \eqref{eq:secondlinearization} for $j=1,2$ cancels both the linear term and the common geometric stress $T^{\rm geom}_{\lambda,\mu}$. Denote by
	\[
	\alpha=A_1-A_2,\quad\beta=B_1-B_2,\quad\gamma=C_1-C_2.
	\]
	Then we obtain the distributional identity
	\begin{equation}\label{eq:divTsolutions}
		\Div T_{\alpha,\beta,\gamma}(e(v_1),e(v_2))=0\quad\text{in }\Om.
	\end{equation}
	
	For each fixed pair $g_1,g_2$, the parameters $\varepsilon_1,\varepsilon_2$ can be taken small enough that $\varepsilon_1g_1+\varepsilon_2g_2$ satisfies the data bound in Theorem~\ref{thm:mainnonlinear}. In particular, \eqref{eq:divTsolutions} holds for every pair of linear solutions used in the Runge approximation. Given $f,h\in C_c^\infty(\Om;\R^3)$, Corollary~\ref{prop:runge} gives $g_{1,n},g_{2,n}\in C_c^\infty(W_1;\R^3)$ whose linear solutions $v_{1,n},v_{2,n}$ satisfy $v_{1,n}-g_{1,n}\to f$ and $v_{2,n}-g_{2,n}\to h$ in $X$. Again using the exterior data vanishing in $\Om$, the solutions converge to $f,h$ in $H^1(\Om)$. Write their strains as $E_n,H_n$, and put $E=e(f), H=e(h)$. Then
	\begin{equation}\label{eq:L1products}
		\|E_nH_n-EH\|_1\leq\|E_n-E\|_2\|H_n\|_2+\|E\|_2\|H_n-H\|_2\longrightarrow0.
	\end{equation}
	The other products in \eqref{eq:Tpolar} satisfy the same type of estimate. Since $\alpha,\beta,\gamma\in L^\infty(\Om)$, it follows that $T_{\alpha,\beta,\gamma}(E_n,H_n)$ converges to $T_{\alpha,\beta,\gamma}(E,H)$ in $L^1(\Om)$.
	Testing \eqref{eq:divTsolutions} against any $\phi\in C_c^\infty(\Om;\R^3)$ and using $\nabla\phi\in L^\infty(\Om)$
	to pass to the limit gives
	\begin{equation}\label{eq:divTall}
		\Div T_{\alpha,\beta,\gamma}(e(f),e(h))=0
		\quad\text{for all }f,h\in C_c^\infty(\Om;\R^3).
	\end{equation}
	
	\subsection{Localized polynomial tests and recovery of all three coefficients}
	We first freeze the coefficients by the same localization argument as in Lemma~\ref{lem:roughidentification}, now applied to the trilinear weak identity \eqref{eq:divTall}. Choose a common Lebesgue point $x_0$ of $\alpha,\beta,\gamma$. For fixed $f,h,\phi\in C_c^\infty(B_1;\R^3)$, put
	\[
	f_r(x)=r f((x-x_0)/r),\quad h_r(x)=r h((x-x_0)/r),\quad
	\phi_r(x)=r\phi((x-x_0)/r).
	\]
	For $0<r<\operatorname{dist}(x_0,\partial\Om)$, these fields are compactly supported in $\Om$. We apply the weak form of
	\eqref{eq:divTall} and substitute $x=x_0+ry$. The first derivatives of the rescaled fields have no factor of $r$, and dividing the identity by $r^3$ yields
	\[
	\int_{B_1} T_{\alpha(x_0+ry),\beta(x_0+ry),\gamma(x_0+ry)}(e(f),e(h)):\nabla\phi\dd y=0.
	\]
	Let $\alpha_0=\alpha(x_0)$, $\beta_0=\beta(x_0)$, $\gamma_0=\gamma(x_0)$. By the Lebesgue-point property, the three
	rescaled coefficients converge to $\alpha_0,\beta_0,\gamma_0$ in $L^1(B_1)$. The gradients of the fixed test fields are bounded, and the stress depends linearly on the coefficients. Passing to the limit gives
	\begin{equation}\label{eq:frozenABC}
		\int_{B_1}T_{\alpha_0,\beta_0,\gamma_0}(e(f),e(h)):\nabla\phi\dd y=0.
	\end{equation}
	
	Choose $\chi\in C_c^\infty(B_1)$ with $\chi=1$ on $B_{1/2}$. We multiply each polynomial field used in the following tests by $\chi$. In applying \eqref{eq:frozenABC}, we choose the test field $\phi\in C_c^\infty(B_{1/2};\R^3)$. Thus all derivatives of the cutoff vanish on the support of $\phi$, and the strains and the divergence calculations below are exactly those of the displayed polynomial fields. In particular, \eqref{eq:frozenABC} makes their rowwise stress divergence vanish in $B_{1/2}$.
	Let $R_i=\ee_i\otimes\ee_i$ and $J=\ee_1\otimes\ee_2+\ee_2\otimes\ee_1$. The matrix $J$ has only $J_{12}=J_{21}=1$, and $R_i$ is the $i$th diagonal matrix unit.
	
	Combining higher-order linearization, Runge approximation, and localized polynomial tests, we next prove Theorem~\ref{thm:mainnonlinear} regarding the simultaneous recovery of \(\lambda,\mu,A,B,C\).
	\begin{proof}[Proof of Theorem~\ref{thm:mainnonlinear}]
		We first recover $A$ by showing that $\alpha=A_1-A_2$ vanishes. To isolate $\alpha_0$, we choose polynomial fields whose strains satisfy $\tr E=\tr H=E:H=0$, so that the $\beta_0$- and $\gamma_0$-terms in \eqref{eq:Tpolar} vanish.
		
		\emph{First test: recovery of $\alpha_0$.}
		Choose
		\begin{equation}\label{eq:testA}
			f=(0,y_2,-y_3),\quad h=(0,y_1^2/2,0).
		\end{equation}
		Recall $(\nabla f)_{ij}=\partial_jf_i$. Hence
		\[
		\nabla f=\begin{pmatrix}0&0&0\\0&1&0\\0&0&-1\end{pmatrix},\quad
		\nabla h=\begin{pmatrix}0&0&0\\y_1&0&0\\0&0&0\end{pmatrix},
		\]
		and therefore
		\[
		E=e(f)=\operatorname{diag}(0,1,-1),\quad H=e(h)=\tfrac{y_1}{2}J.
		\]
		Direct multiplication gives
		\[
		EH=\tfrac{y_1}{2}\begin{pmatrix}0&0&0\\1&0&0\\0&0&0\end{pmatrix},\quad
		HE=\tfrac{y_1}{2}\begin{pmatrix}0&1&0\\0&0&0\\0&0&0\end{pmatrix}.
		\]
		Thus $EH+HE=y_1J/2$, while $\tr E=\tr H=E:H=0$. Substituting into \eqref{eq:Tpolar} removes both the $\beta_0$ and $\gamma_0$ terms:
		\[
		T(E,H)=\begin{pmatrix}
			0& \alpha_0y_1/2&0\\
			\alpha_0y_1/2&0&0\\0&0&0
		\end{pmatrix}.
		\]
		Its rowwise divergence is
		\[
		\Div T=\big(\partial_2(\alpha_0y_1/2),\, \partial_1(\alpha_0y_1/2),\,0\big)=(0,\alpha_0/2,0).
		\]
		Equation~\eqref{eq:frozenABC} makes this vector zero, so $\alpha_0=0$.
		
		\emph{Second test: recovery of $\beta_0$.}
		Choose
		\begin{equation}\label{eq:testB}
			f=(0,y_2,0),\quad h=(0,y_1^2/2,0).
		\end{equation}
		Now $E=R_2$, $H=y_1J/2$, and the two products $EH,HE$ are the same as in the first test. The traces change to
		\[
		\tr E=1,\quad\tr H=0,\quad E:H=0.
		\]
		Hence, we have
		\begin{equation*}
			T(E,H)=\alpha_0\tfrac{y_1}{2}J+2\beta_0(1\cdot\tfrac{y_1}{2}J+0+0)+0=(\alpha_0/2+\beta_0)y_1J.
		\end{equation*}
		Only entries $(1,2)$ and $(2,1)$ are nonzero. The rowwise divergence is therefore
		\[
		\Div T=(0,\alpha_0/2+\beta_0,0)=0.
		\]
		The first test gave $\alpha_0=0$, so $\beta_0=0$.
		
		\emph{Third test: recovery of $\gamma_0$.}
		Take
		\begin{equation}\label{eq:testC}
			f=(0,y_2,0),\quad h=(y_1^2/2,0,0).
		\end{equation}
		Their gradients are diagonal, so $E=R_2$ and $H=y_1R_1$. Since $R_1R_2=R_2R_1=0$,
		\[
		EH=HE=0,\quad E:H=0,\quad\tr E=1,\quad\tr H=y_1.
		\]
		Substitution into \eqref{eq:Tpolar} gives
		\begin{align*}
			T(E,H)=2\beta_0(y_1R_1+y_1R_2)+2\gamma_0y_1I=\operatorname{diag}\big(2(\beta_0+\gamma_0)y_1, 2(\beta_0+\gamma_0)y_1,2\gamma_0y_1\big).
		\end{align*}
		The rowwise divergence is therefore
		\[
		\Div T=\big(2(\beta_0+\gamma_0),0,0\big)=0.
		\]
		The second test gave $\beta_0=0$, hence $\gamma_0=0$.
		
		In brief, the three selected divergence components give
		\begin{equation}\label{eq:matrixABC}
			\begin{pmatrix}1/2&0&0\\1/2&1&0\\0&2&2\end{pmatrix}
			\begin{pmatrix}\alpha_0 \\ \beta_0\\ \gamma_0\end{pmatrix}=0.
		\end{equation}
		This system separates all three coefficients. The previous argument gives $\alpha=\beta=\gamma=0$ at every common Lebesgue point. Since these points have full measure in $\Om$, we conclude that $A_1=A_2$, $B_1=B_2$, and $C_1=C_2$ almost everywhere in $\Om$. Together with \eqref{eq:firstrecovery}, this proves Theorem~\ref{thm:mainnonlinear}.
	\end{proof}
	
	\section{Conclusions and future directions}\label{sec:conclusion}
	In this paper, we established uniqueness for bounded measurable reciprocal elasticity tensors from partial exterior data, with the Euclidean
	fractional Laplacian and the constant exterior tensor fixed. In the isotropic case, continuous ordered contrasts yield
	uniqueness from either one input with nonzero divergence or scalar measurements at one exterior point with varying inputs.
	For $1/2\leq s<1$, we further recovered all five coefficients $\lambda,\mu,A,B,C$ from small nonlinear exterior data.
	The proofs combine entanglement, Runge approximation, localization at Lebesgue points, and higher-order linearization.
	
	A natural next step is to obtain quantitative stability estimates under suitable a priori assumptions and to develop reconstruction procedures for partial exterior data. Such estimates should describe how errors in the measurements affect coefficient recovery and how this dependence varies with the exterior input and observation regions.
	
	Further questions concern the assumptions used for sparse measurements. When both Lam\'e coefficients are unknown, it
	would be useful to determine whether the ordering and continuity conditions can be weakened, possibly by using finitely many
	suitably chosen inputs. For the nonlinear problem, extending the recovery result to $0<s<1/2$ would require a functional
	setting that controls the quadratic gradient terms. The corresponding well-posedness and approximation properties
	provide further problems for investigation.
	
	\subsection*{Acknowledgments}
	L. Li would like to thank Professor  Gunther Uhlmann for suggesting the problem.
	S. Fu is supported by the Fundamental Research Funds for the Central Universities, NPU, under grant number D5000250416, the Natural Science Basic Research Program of Shaanxi under grant number 2026JC-YBQN-0003, and the key
	program of the National Natural Science Foundation of China under grant number 62433020. L. Li is supported by the Startup Fund of Yau Mathematical Sciences Center, Tsinghua University under grant number 53331005526.
	
	\subsection*{Data availability}
	No datasets were generated or analyzed during the current study.
	
	\subsection*{Conflict of Interests} Hereby the authors declare there are no conflicts of interest.
	
	\bibliographystyle{plain}
	\bibliography{references}
	
\end{document}